\documentclass{scrartcl}

\title{
Three-barrier optimal  strategies for  dividend-injection problem for spectrally negative L\'evy processes}

\author{Ronnie Loeffen\footnote{ronnie.loeffen@liverpool.ac.uk;
Institute for Financial and Actuarial Mathematics, University of Liverpool, Mathematical Sciences
building, Liverpool L69 7ZL, United Kingdom} \; and
\; Zbigniew Palmowski\footnote{zbigniew.palmowski@gmail.com;
Faculty of Pure and Applied Mathematics,
Wroc\l aw University of Science and Technology,
Wyb. Wyspia\'nskiego 27, 50-370 Wroc\l aw, Poland}
}

\date{\today}

\usepackage[english]{babel}
\usepackage{amssymb}
\usepackage{graphicx}
\usepackage{epsfig}

\usepackage{amsmath,amsthm,verbatim}
\usepackage{hyperref,bookmark}
\usepackage{amsrefs}
\usepackage[inline]{enumitem}

\newtheorem{theorem}{Theorem}

\newtheorem{lemma}[theorem]{Lemma}

\newtheorem{proposition}[theorem]{Proposition}

\theoremstyle{definition}
\newtheorem{definition}[theorem]{Definition}

\theoremstyle{remark}

\numberwithin{equation}{section}

\newcommand{\exit}{{\mbox{\, \vspace{3mm}}} \hfill\mbox{$\blacksquare$}}
\newcommand{\astar}{a^*_+}

\usepackage[colorinlistoftodos]{todonotes}
\presetkeys{todonotes}{size=\scriptsize}{}

\begin{document}
\maketitle \pagestyle{myheadings} \markboth{R. Loeffen and Z. Palmowski} {Dividend-injection problem for L\'evy processes}

\begin{abstract}
We study an optimal dividend and capital injections problem where one wants to maximise the expected present value of the dividends minus the cost of the capital injections in the setting where the uncontrolled capital evolves as a spectrally negative L\'evy process and either capital has to be injected or bankruptcy has to be declared whenever the capital level is strictly negative.  What is new is that we allow for the multiplicative cost factor of the capital injections to be higher when the capital level is strictly negative. Under the condition that the tail of the L\'evy measure is log-convex, we derive an optimal strategy for this control problem. We in particular show that it can be optimal to bring capital back up to a strictly positive buffer level whenever it drops below this level unless an adverse event results in a too low capital level in which case bankruptcy is declared. A key novel element in the proof is the derivation of a monotonicity property of a particular integral/integro-differential equation. We also derive various other unimodality properties that are useful for computing the implicitly defined optimal values of the parameters of the typical optimal strategy.

\medskip

\noindent\textbf{Keywords}: spectrally negative L\'evy process; optimal control; dividends; capital injections; renewal
equations.\\

\end{abstract}

\section{Introduction}\label{sec:intro}

In this paper we study an optimal dividend and capital injections problem in the case where the uncontrolled (economic) capital process of the company, denoted by $X$, is a spectrally negative L\'evy process. Dividends are subtracted from the capital and given to shareholders whereas capital injections are raised, at a cost, from shareholders and are added to the capital of the company. What is new in our setting is that the multiplicative cost/penalty factor associated with the capital injections is not assumed to be constant but instead depends on the level of the capital: if this level is strictly negative at the time of a capital injection, the penalty factor is $\kappa_-$, otherwise it is $\kappa_+$, where $1<\kappa_+\leq \kappa_-<\infty$. This assumption reflects that it can be more difficult, and thus more costly, to raise capital at a time when the capital level is strictly negative as opposed to positive.   Further, we consider the setting where capital injections are optional and not mandatory, which means that whenever the capital level becomes strictly negative, the company has the option to either raise capital to bring immediately the capital back to a positive level or to declare bankruptcy, after which no more dividends are paid out. The aim is to choose the dividend and capital injections strategy to maximise the expected present value of the dividend payments minus the cost of the capital injections which we simply refer to as the shareholder value.

Our main result is that, under the assumption that the L\'evy measure, denoted by $\Pi$, of the spectrally negative L\'evy process has a log-convex tail, an optimal strategy is either a pure dividend barrier strategy or a so-called $(b,c,r)$-strategy. By a pure dividend barrier strategy with barrier level $a\geq 0$ we mean the strategy where there are no capital injections at all and dividends are paid, in a minimal way, to keep the capital of the company from exceeding the level $a$, whereas  a $(b,c,r)$-strategy with $b\geq c\geq 0$ and $r>0$ is the strategy where dividends are paid out, in a minimal way,  to keep the capital  from exceeding the level $b$ and capital injections are made, in a minimal way, to keep the capital level from dropping below $c$ for any length of time, unless the capital drops below the level $-r$ in which case bankruptcy is declared. 

In the special case where the penalty factor is constant, i.e. $\kappa_+=\kappa_-$, our main result has been previously derived in 
\cite{lokka_zervos},  
\cite{GajekKuciniski} and 
\cite{avram_goreac_li_wu}
for the case where, respectively, $X$ is a Brownian motion plus drift, a spectrally negative L\'evy process and a compound Poisson risk process with exponentially distributed jumps. Also such a result has been derived in \cite{zhu_yang} in the case where $X$ is a diffusion process with a certain growth restriction. 
If $\kappa_+=\kappa_-$, it is suboptimal to inject capital when the capital level is strictly positive and so either a pure dividend barrier strategy or a $(b,0,r)$-strategy is optimal. One of our findings is that if $\kappa_+<\kappa_-$, then a $(b,c,r)$-strategy with $c>0$ can become optimal. In \cite{hugonnier_morellec} a variant of the problem is considered where there is a constant additive cost, but no multiplicative cost, associated with the capital injections in the case where $X$ is the sum of a Brownian motion and a compound Poisson risk process with exponentially distributed jumps.

There is also a large body of literature on optimal dividend and capital injections problems where $\kappa_+=\kappa_-$ and the capital injections are mandatory, i.e. the company is not allowed to declare bankruptcy and injections must be made to avoid a negative capital level for any length of time, see e.g.~\cite{shreve_etal}, \cite{palmdiv}, \cite{kulschm}, \cite{bayraktar_etal}, \cite{noba}  for the case where $X$ is, respectively, a diffusion process,  a spectrally negative L\'evy process, a compound Poisson risk process, a spectrally positive L\'evy process and a general L\'evy process. In these papers it is shown that if $X$ has stationary and independent increments and has a finite first moment,\footnote{In \cite{noba} some smoothness conditions are imposed as well in the case where $X$ has paths of unbounded variation.} then a $(b,0,\infty)$-strategy is optimal. In contrast, in our case where the capital injections are optional, we need to impose a monotonicity property (namely, log-convexity) on the tail of the L\'evy measure in order to guarantee that a relatively simple strategy is optimal. 

It is well-known that for optimal dividend problems with no capital injections a more exotic strategy than the simple barrier strategy can be optimal, see e.g.~\cite{AM} and \cite{app2012}, and the situation is similar when capital injections are optional instead of mandatory. Though note that if $X$ is not a L\'evy process and capital injections are mandatory, then an optimal strategy is not necessarily a $(b,0,\infty)$-strategy, see \cite{shreve_etal}*{Section 5} for an example where $X$ is a particular diffusion process. For pure optimal dividend problems where $X$ is a spectrally negative L\'evy process, the log-convexity condition on the tail of $\Pi$ appeared first in \cite{loeffenrenaud}, with the earlier papers \cite{Loeffen1} and \cite{KRS} assuming a stronger condition on $\Pi$, in order to guarantee that a (pure) dividend barrier strategy is optimal. Some examples of L\'evy measures with a completely monotone, and thus log-convex, tail can be found in \cite{Loeffen1}*{Section 6}. 

The proof of our main result will follow the standard approach of (i) establishing a semi-explicit expression,  as a function of the initial capital and in terms of the scale functions of spectrally negative L\'evy processes, for the shareholder value of the two types of control strategies mentioned above, (ii) maximising the shareholder value with respect to the parameter(s) of the two strategy types (i.e. $a$ for the pure dividend barrier and $b,c,r$ for the $(b,c,r)$-strategy) and (iii) showing that the resulting function is the value function of our optimal control problem by verifying that it satisfies certain conditions of a so-called verification lemma. This approach is in particular taken by Gajek and Kuci\'nski  \cite{GajekKuciniski}, who, recall, deal with the $\kappa_+=\kappa_-$ case.
There are however some notable differences. First, because the capital injections level $c$ in the $(b,c,r)$-strategy is not necessarily $0$, we need to maximise over three parameter instead of two, which makes the analysis significantly more complicated. 
Second, for the $\kappa_+<\kappa_-$ case we use directly the log-convexity of the tail of $\Pi$ instead of the log-convexity of the derivative of the scale function (note that the latter is implied by the former, see \cite{loeffenrenaud}*{Theorem 1.2}), see in particular Lemma \ref{lem_phiprimequasiconvex} below. As a key tool in our proof of this lemma, we derive in Theorem \ref{thm_renewal} a new monotonicity property for the solution to a certain generalised renewal equation driven by the L\'evy triplet of $X$, which we think is of independent interest. Another difficulty in the analysis is that the optimal parameters of the $(b,c,r)$-strategy are implicitly defined as the maximiser/minimiser or root/zero of particular functions. We will show however that they are the (unique local) extremum of a unimodal function, or equivalently, the (unique) root of a strictly monotone function in a bounded interval, which is beneficial for the analysis as well as for numerical computation.


The rest of the paper is organised as follows. In the next section we define some basic terminology and notation and go over some preliminaries on spectrally negative L\'evy processes and their scale functions, whereas in Section \ref{sec:mon} we provide the aforementioned monotonicity property associated with a  generalised renewal equation. In Section \ref{sec:value} we precisely define the $(b,c,r)$-strategy and derive an expression in terms of scale functions for the shareholder value associated with this strategy. Then in Section \ref{sec:optimalbarriers} we select, in reverse order, the parameters $b,c,r$ that will maximise the shareholder value and determine various monotonicity properties of particular functions that will later come in handy for proving optimality of the resulting $(b,c,r)$-strategy as well as for numerical computing the optimal parameters in examples. In Section \ref{sec:optimal} we finally rigorously define our optimal control problem, provide a verification lemma and then state and prove our main result (Theorem \ref{thm_main_detailed}). Section \ref{sec:example} concludes with some numerical examples that illustrate the different type of strategies that can be optimal and how one can numerically obtain the parameter value(s) behind the optimal strategy.

\section{Preliminaries}\label{sec:prel}

We use the terminology increasing and strictly increasing instead of nondecreasing and increasing. Similarly, we use positive and strictly positive instead of nonnegative and positive. With $f:I\to\mathbb R$ a function where $I\subset\mathbb R$ is an interval, we say that $f$ is strongly increasing/decreasing if $f$ is continuously differentiable on $I$ with a strictly positive/negative derivative. We say that $f$ is  (strictly/strongly) quasi-convex if $f$ is continuous and there exists $a\in I\cup\{-\infty,\infty\}$ such that $f$ is (strictly/strongly) decreasing on $(-\infty,a)\cap I$ and (strictly/strongly) increasing on $(a,\infty)\cap I$. Further, $f$ is called (strictly/strongly) quasi-concave if $-f$ is (strictly/strongly) quasi-convex. A function $f:(0,\infty)\to[0,\infty)$ is called log-convex if $\log f$ is convex on $(0,\infty)$. If $f$ is log-convex and $f(x)=0$ for some $x>0$ then it is easy to see that $f(x)=0$ for all $x>0$. If $f$ is strictly positive and log-convex then it is not difficult to show that $x\mapsto \frac{f(x+\lambda)}{f(x)}$ is increasing on $(0,\infty)$ for any given $\lambda>0$. Note that if $f$ is log-convex, then it is convex and has an increasing density on $(0,\infty)$.
%
When there is a possibility for confusion $\int_a^b$ means $\int_{[a,b]}$ and $\int_{a+}^b$ means $\int_{(a,b]}$. Further $a\vee b=\max\{a,b\}$ and $a\wedge b=\min\{a,b\}$.

\bigskip

Next, we provide some preliminaries on spectrally negative L\'evy processes and their scale functions. We refer to \cite{Kbook}*{Chapter 8} and \cite{scalereview} for more information on this topic. Let $(\Omega,\mathcal F)$ be a measurable space and $(\mathbb P_x)_{x\in\mathbb R}$ a family of probability measures and $X=\{X_t:t\geq 0\}$ a stochastic process on $(\Omega,\mathcal F)$  such that, under $\mathbb P_x$, $X$ is a spectrally negative L\'evy process starting at $x$. By this we mean that $X$ has stationary and independent increments, no positive jumps, does not have decreasing sample paths and $\mathbb P_x(X_0=x)=1$.
The moment generating function $\mathbb E_x [\mathrm e^{\lambda X_t}]$ exists for all $\lambda\geq 0$ and by the L\'evy-Khintchine formula it is of the form  $\mathbb E_x [\mathrm e^{\lambda X_t}] = \mathrm e^{\lambda x + t\psi(\lambda)}$ where the Laplace exponent $\psi$ is given by
 \begin{equation}\label{laplexp}
 	\psi(\lambda)= \gamma\lambda + \frac12\sigma^2\lambda^2 - \int_0^\infty \left( 1-\mathrm e^{-\lambda \theta} - \lambda \theta \mathbf 1_{\{\theta\leq 1\}} \right) \Pi(\mathrm d \theta), \quad \lambda\geq0,
 \end{equation}
for some $\gamma\in\mathbb R$, $\sigma\geq 0$ and Borel measure $\Pi$ on $[0,\infty)$ satisfying $\Pi\{0\}=0$ and  $\int_0^\infty (1\wedge\theta^2)\Pi(\mathrm d \theta)<\infty$. The parameter $\sigma$ is called the Gaussian coefficient, $\Pi$ the L\'evy measure and $(\gamma,\sigma,\Pi)$ is referred to as the L\'evy triplet, which specifies the L\'evy process uniquely. 
The tail of $\Pi$ is denoted by 
\begin{equation*}
\overline\Pi(\theta):=\Pi(\theta,\infty), \quad \theta>0.
\end{equation*}
For later reference we note that, using Tonelli,  we can rewrite $\psi(\lambda)$ for $\lambda\geq 0$ as,
\begin{equation}\label{repr_laplexp}
	\begin{split}
		\psi(\lambda) 
		= & \gamma\lambda + \tfrac12\sigma^2\lambda^2 - \int_0^1 \left( \int_0^\theta \lambda \left(  \mathrm e^{-\lambda y} - 1  \right) \mathrm d y \right) \Pi(\mathrm d \theta) - \int_1^\infty \left( \int_0^\theta   \lambda\mathrm e^{-\lambda y} \mathrm d y \right) \Pi(\mathrm d \theta) \\
		= & \lambda \left( \gamma + \tfrac12\sigma^2\lambda - \int_0^1 \left(  \mathrm e^{-\lambda y} - 1  \right) \Pi(y,1] \mathrm d y - \int_0^\infty\mathrm e^{-\lambda y} \overline\Pi(y\vee 1) \mathrm d y \right).
	\end{split}
\end{equation}
The spectrally negative L\'evy process has paths of bounded variation (BV) if $\sigma=0$ and $\int_0^1\theta\Pi(\mathrm d\theta)<\infty$; otherwise the paths are of unbounded variation (UBV). We will refer to the former case as simply the BV case and the latter as the UBV case. We further introduce the parameter 
\begin{equation}\label{drift_param}
	p:=\gamma+\int_0^1\theta\Pi(\mathrm d\theta).
\end{equation}
If  $\int_0^1\theta\Pi(\mathrm d\theta)<\infty$, then $p<\infty$ and we call $p$ the drift of $X$. In the BV case we have $p>0$ as otherwise $X$ would have decreasing sample paths which is excluded.
Associated with  $X$ is the operator $\mathcal A_q$, with $q\geq 0$,  which is defined by
\begin{equation}\label{genfuncgen}
	\begin{split}
		\mathcal A_q f(x) = & \gamma f'(x) + \frac12\sigma^2 f''(x) + \int_0^\infty (f(x-z)-f(x)+f'(x)z\mathbf 1_{\{z\leq 1\}} ) \Pi(\mathrm dz) - qf(x) .
	\end{split}
\end{equation}
The function $x\mapsto	\mathcal A_q f(x)$ is well-defined on $(0,\infty)$ for measurable functions $f:\mathbb R\to\mathbb R$ that are bounded on $(-\infty,1]$, once continuously differentiable on $(0,\infty)$ in the BV case and twice continuously differentiable on $(0,\infty)$ in the UBV case. We denote the space consisting of such functions $f$ by $\mathcal D_{\mathcal A}$.


\medskip




For $q\ge0$, there exists a function $W^{(q)}: [0,\infty) \to [0,\infty)$,
called the ($q$-)scale function, that is continuous, strictly increasing and has Laplace transform
\begin{equation}\label{def_scale}
 \int_0^\infty \mathrm e^{-\lambda x} W^{(q)}(x)\mathrm d x = \frac{1}{\psi(\lambda)-q} \quad \text{for $\lambda>0$ sufficiently large}.
\end{equation}
The domain of $W^{(q)}$ is extended to the entire real axis by setting $W^{(q)}(x)=0$ for $x<0$. If $\overline\Pi$ is continuous on $(0,\infty)$ (which we will always assume), then $W^{(q)}$ is continuously differentiable on $(0,\infty)$ with a strictly positive derivative $W^{(q)\prime}$. If $\sigma>0$, then $W^{(q)}$ is twice continuously differentiable on $(0,\infty)$. By integration by parts,
\begin{equation}\label{lapl_derivscale}
	\int_0^\infty \mathrm e^{-\lambda x} W^{(q)\prime}(x)\mathrm d x = \frac{\lambda}{\psi(\lambda)-q} - W^{(q)}(0) \quad \text{for $\lambda>0$ sufficiently large}.
\end{equation}
We will use the following notation
\begin{equation}\label{scale_measure}
W^{(q)}(\mathrm d z):= W^{(q)\prime}(z)\mathrm d z + W^{(q)}(0)\delta_0(\mathrm d z), \quad z\geq 0,
\end{equation}
where $\delta_a(\mathrm d z)$ the Dirac mass at $a$ and, with abuse of notation,
\begin{equation*}
W^{(q)}(x-\mathrm d z):= W^{(q)\prime}(x-z)\mathrm d z + W^{(q)}(0)\delta_x(\mathrm d z), \quad x\geq 0, z\in[0,x].
\end{equation*}
The value of
the scale function and its derivative at zero are given by
\begin{equation}\label{derivscale_at0}
\begin{split}
W^{(q)}(0) = &
\begin{cases}
\frac{1}{p} & \text{in the BV case}, \\
0 & \text{in the UBV case},
\end{cases} \\
W^{(q)\prime}(0):=\lim_{x\downarrow 0}W^{(q)\prime}(x)
= &
\begin{cases}
\infty & \text{if $\sigma=0$ and $\Pi(0,\infty)=\infty$}, \\
\frac{2}{\sigma^2} &\text{if $\sigma>0$}, \\
\frac{\Pi(0,\infty)+q}{p^2} & \text{if $\sigma=0$ and $\Pi(0,\infty)<\infty$},
\end{cases} 
\end{split}
\end{equation}



Next, we recall some fluctuation identities from the literature for $X$ as well as $X^b=\{X_t^b:t\geq0\}$, the latter denoting
the process $X$ but reflected from above at the level $b\in\mathbb R$, i.e.
\begin{equation}\label{refl_process}
X^b_t = X_t - \left(\sup_{0\leq s\leq t}X_s-b\right)\vee 0, \quad t\geq 0.
\end{equation}
With the following first passage times,
\begin{equation}\label{taus}
	\tau_c^-:=\inf\{t>0:X_t<c\}, \quad \tau_b^+:=\inf\{t>0:X_t>b\}, \quad S_{b, c}:=\inf\{t\geq 0: X_t^b<c\},
\end{equation}
we have, for $c\leq b$,
\begin{equation}\label{twoex}
\mathbb E_x\left[\mathrm e^{-q \tau_b^+}\mathbf{1}_{\{\tau_b^+< \tau_c^-\}}\right] = \frac{W^{(q)}(x-c)}{W^{(q)}(b-c)}, \quad x\leq b,
\end{equation}

\begin{equation}\label{value_barrierstrat}
\mathbb E_x \left[  \int_0^{S_{b,c}} \mathrm e^{-qt} \mathrm d (X_t-X_t^b) \right] = 
\begin{cases}
\frac{W^{(q)}(x-c)}{W^{(q)\prime}(b-c)} & \text{if $x\leq b$}, \\
x-b + \frac{W^{(q)}(b-c)}{W^{(q)\prime}(b-c)} & \text{if $x>b$}.
\end{cases} 
\end{equation}
see \cite{Kbook}*{Theorem 8.1} and \cite{palmdiv}*{Equation (5.1)}. Further, fix $c\in\mathbb R$ and assume $f:\mathbb R\to\mathbb R$ is such that $x\mapsto f(x-c)\in\mathcal D_{\mathcal A}$. Then by \cite{loeffen_overshoot}, for $c<x\leq b$ and $q\geq 0$,
\begin{multline}\label{overshoot_X}
%
\mathbb E_x  \Big[ \mathrm e^{-q \tau_c^-}  f(X_{\tau_c^-})  \mathbf 1_{\{ \tau_c^-<\tau_b^+ \}}  \Big]
=   f(x)  - \frac{W^{(q)}(x-c)}{W^{(q)}(b-c)}      f(b) \\
 + \int_c^b   \mathcal A_q  f(z) \left[ \frac{W^{(q)}(x-c)}{W^{(q)}(b-c)} W^{(q)}(b- z)  -  W^{(q)}(x-z) \right] \mathrm dz
\end{multline}
and 
\begin{multline}\label{overshoot_refl}
\mathbb E_x  \Big[ \mathrm e^{-q S_{b,c}}  f(X^b_{S_{b,c}})  \Big]
=   f(x)  - \frac{ W^{(q)}(x-c) }{ W^{(q)\prime}(b-c)}    f'(b) \\
 + \int_c^b   \mathcal A_q f(z) \left[ \frac{W^{(q)}(x-c)}{W^{(q)\prime}(b-c)} W^{(q)}(b-\mathrm dz) - W^{(q)}(x-z)\mathrm dz \right],
\end{multline}
see also Proposition 5.5 in \cite{app2012}, which deals with the special case where $f$ is linear on $(c,\infty)$ and left-differentiable at $c$.

We end this section with the following lemma where a few results are collected under the assumption that the tail of $\Pi$ is log-convex.
\begin{lemma}\label{lem_prop_logconvextail}
Assume $\overline\Pi(\cdot)$ is log-convex.	Then the following holds.
\begin{enumerate}[label=(\roman*),ref=(\roman*)]
\item\label{item_loeffenrenaud} For each $q\geq 0$, $W^{(q)\prime}$ is log-convex on $(0,\infty)$ and there exists $0\leq a_-^*\leq a_+^*\leq\infty$ such that the left-derivative of $W^{(q)\prime}$ 
 is strictly negative on $(0,a_-^*)$, equal to $0$ on $(a_-^*,a_+^*)$ and strictly positive on $(a_+^*,\infty)$. Moreover, if $q>0$, then $a_+^*<\infty$.

\item\label{item_scale2ndderiv} If $\sigma>0$, then, for each $q\geq 0$, $\int_0^\infty \mathrm e^{-\lambda x} |W^{(q)\prime\prime}(x)|\mathrm d x$ for $\lambda>0$ sufficiently large and 
\begin{equation*}
	W^{(q)\prime\prime}(0):=\lim_{x\downarrow 0}W^{(q)\prime\prime}(x) = 
	\begin{cases}
	 -\frac{4p}{\sigma^4}  & \text{if $\int_0^1\theta\Pi(\mathrm d\theta)<\infty$}, \\
	 -\infty  & \text{if $\int_0^1\theta\Pi(\mathrm d\theta)=\infty$}.
	\end{cases}
\end{equation*}

\item\label{item_ratiolevymeas}  For any $r,q>0$, $x\mapsto\frac{\overline\Pi(x+r)+q}{\overline \Pi(x)+q}$ is strictly increasing on $(0,\infty)$, provided $\Pi\neq 0$.

\end{enumerate}		
\end{lemma}
\begin{proof}[\textbf{Proof}]
\ref{item_loeffenrenaud}. The first claim is Theorem 1.2 in \cite{loeffenrenaud}. The second claim then follows because a log-convex function is convex and thus has an increasing left-derivative. The last claim is because $W^{(q)\prime}(x)\to\infty$ as $x\to\infty$ if $q>0$.

\ref{item_scale2ndderiv}. As $W^{(q)\prime}$ is continuously differentiable we have, for $\lambda>0$ sufficiently large, by Tonelli,  part \ref{item_loeffenrenaud} and \eqref{lapl_derivscale}-\eqref{derivscale_at0},
	\begin{equation*}
	\begin{split}
		\int_0^\infty \mathrm e^{-\lambda x} |W^{(q)\prime\prime}(x)|\mathrm d x
		= &\int_0^\infty \int_x^\infty  \lambda\mathrm e^{-\lambda y}\mathrm d y |W^{(q)\prime\prime}(x)|\mathrm d x \\
		= & \lambda \int_0^\infty \mathrm e^{-\lambda y} \int_0^y |W^{(q)\prime\prime}(x)| \mathrm d x \mathrm d y \\
		= & \lambda \int_0^\infty \mathrm e^{-\lambda y} \left( W^{(q)\prime}(0)-W^{(q)\prime}(y\wedge a_-^*) \right)\mathrm d y \\
		&  + \lambda \int_0^\infty \mathrm e^{-\lambda y} \left( W^{(q)\prime}(y\vee a_-^*)-W^{(q)\prime}(a_-^*)  \right)  \mathrm d y \\
		\leq & W^{(q)\prime}(0) + \lambda\int_0^\infty \mathrm e^{-\lambda y} W^{(q)\prime}(y)\mathrm d y < \infty.
	\end{split}
\end{equation*}
For the second claim, by part \ref{item_loeffenrenaud}, the limit $W^{(q)\prime\prime}(0):=\lim_{x\downarrow 0}W^{(q)\prime\prime}(x)$ exists in $[-\infty,\infty)$. In combination with the first claim of part \ref{item_scale2ndderiv} we are allowed to apply the initial value theorem of Laplace transforms to conclude
\begin{equation*}
\begin{split}
	W^{(q)\prime\prime}(0) = & \lim_{\lambda\to\infty} \lambda	\int_0^\infty \mathrm e^{-\lambda x} W^{(q)\prime\prime}(x)\mathrm d x \\
	= & \lim_{\lambda\to\infty} \left( \frac{\lambda^3}{\psi(\lambda)-q} - \frac2{\sigma^2}\lambda \right) \\
	= & - \frac2{\sigma^2}\lim_{\lambda\to\infty}\lambda^2\frac{ \gamma - \int_0^1 \left(  \mathrm e^{-\lambda y} - 1  \right) \Pi(y,1] \mathrm d y - \int_0^\infty\mathrm e^{-\lambda y} \Pi(y\vee 1,\infty) \mathrm d y - q/\lambda }{\psi(\lambda)-q} \\
	= & -\frac4{\sigma^4}  \left( \gamma + \lim_{\lambda\to\infty}  \int_0^1 \left(  1 - \mathrm e^{-\lambda y}  \right) \Pi(y,1] \mathrm d y \right), 
\end{split}
\end{equation*}
where for the second equality we used \eqref{lapl_derivscale}-\eqref{derivscale_at0} and an integration by parts, for the third \eqref{repr_laplexp} and for the fourth $\lim_{\lambda\to\infty}\frac{\lambda^2}{\psi(\lambda)-q}= \frac2{\sigma^2}$. Now if $\int_0^1\theta\Pi(\mathrm d\theta)<\infty$, then as  $\int_0^1\theta\Pi(\mathrm d\theta)= \int_0^1\Pi(y,1]\mathrm d y$, we see that 	$W^{(q)\prime\prime}(0) =-\frac{4p}{\sigma^4}$, recall \eqref{drift_param}. If $\int_0^1\theta\Pi(\mathrm d\theta)=\infty$, then for any $\epsilon>0$,  
\begin{equation*}
\lim_{\lambda\to\infty}  \int_0^1 \left(  1 - \mathrm e^{-\lambda y}  \right) \Pi(y,1] \mathrm d y \geq \lim_{\lambda\to\infty}  \int_{\epsilon}^1 \left(  1 - \mathrm e^{-\lambda y}  \right) \Pi(y,1] \mathrm d y =\int_{\epsilon}^1 \Pi(y,1] \mathrm d y.
\end{equation*}
Hence by letting $\epsilon\downarrow 0$, $W^{(q)\prime\prime}(0) =-\infty$.

\ref{item_ratiolevymeas}. Denote $f(x)=\frac{\overline\Pi(x+r)+q}{\overline \Pi(x)+q}$. Let $x>x_0>0$. Then with $\pi(z)$ being the left-derivative of $-\overline\Pi(z)$ which forms a density of $\Pi$ we have
\begin{equation*}
	\begin{split}
		f(x) - f(x_0)
		= & \frac{\overline\Pi(x+r)\overline \Pi(x_0) - \overline\Pi(x_0+r)\overline\Pi(x)}{(\overline \Pi(x)+q)(\overline \Pi(x_0)+q)} \\
		& + q \frac{\overline\Pi(x+r)+\overline \Pi(x_0) - \overline\Pi(x_0+r)-\overline\Pi(x) }{(\overline \Pi(x)+q)(\overline \Pi(x_0)+q)} \\
		\geq &  q \frac{\int_0^r (\pi(x_0+y)-\pi(x+y))\mathrm d y}{(\overline \Pi(x)+q)(\overline \Pi(x_0)+q)},
	\end{split}
\end{equation*}
where the inequality is because $\overline\Pi$ is log-convex, recall the beginning of Section \ref{sec:prel}. Since $\pi$ is decreasing because $\overline\Pi$ is (log-)convex, it follows that if $f(x)=f(x_0)$ then, for some $c\geq 0$, $\pi(z)=c$  for all $z$ in a non-empty interval $I$ of length $x-x_0$. We argue that this cannot happen and so we must have $f(x)>f(x_0)$ proving the claim. Indeed, if $c>0$ then on $I$, the density of $\log\overline\Pi(\cdot)$ which is given by $\frac{-\pi(z)}{\overline\Pi(z)}=\frac{-c}{\overline\Pi(z)}$, is strictly decreasing which violates the log-convexity of $\overline\Pi$. On the other hand, if $c=0$, then $\pi$ is 0 on $(z,\infty)$ for any $z\in I$  as $\pi$ is decreasing, which implies  $\overline\Pi=0$ on $(z,\infty)$ for $z\in I$. But then $\Pi\equiv 0$ by log-convexity.
\end{proof}

\section{Monotonicity property for convolution with scale function}\label{sec:mon}

The next theorem provides a set of sufficient conditions under which the convolution of a given function $f$ with the scale function is strongly quasi-convex. Such convolutions where $f$ depends on the L\'evy measure appear naturally in applications of spectrally negative L\'evy processes, see e.g.~\eqref{overshoot_X}-\eqref{overshoot_refl}. A key element of the proof is to show that this convolution is the unique solution to a particular integral or integro-differential equation (depending on whether the Gaussian coefficient $\sigma=0$ or $\sigma>0$), which we refer to as a generalised renewal equation because it boils down to an ordinary renewal equation in the BV case. In this theorem we use the following notation and terminology. Namely, we write $\widehat g[\lambda]:=\int_0^\infty \mathrm e^{-\lambda x}g(x)\mathrm d x$ for the Laplace transform of a function $g:(0,\infty)\to\mathbb R$ and say that $g$ admits a Laplace transform if $\int_0^\infty \mathrm e^{-\lambda x}|g(x)|\mathrm d x<\infty$ for some $\lambda\geq 0$.

\begin{theorem}\label{thm_renewal}
Assume  $\overline\Pi(\cdot)$ is log-convex and $\Pi\neq 0$. Let $q\geq 0$ and $\alpha\leq 0$. Let $f:(0,\infty)\to\mathbb R$ be a continuous function that admits a Laplace transform and for which there exists $c\geq 0$ such that $x\mapsto\frac{f(x)}{\overline\Pi(x+c)+q}$ is strictly increasing on $(0,\infty)$. If $\int_0^1 \theta\Pi(\mathrm d\theta)=\infty$ and $\sigma=0$, then assume in addition that $\alpha=0$, $f(0):=\lim_{x\downarrow 0}f(x)\in\mathbb R$ and $f$ has a density on $(0,\infty)$ which admits a Laplace transform. Then the function
\[U(x):=\int_0^x f(x-y)W^{(q)}(y)\mathrm d y + \alpha W^{(q)}(x),\quad x> 0,\] is strongly quasi-convex.
\end{theorem}
\begin{proof}[\textbf{Proof}]
Recalling the notation \eqref{scale_measure}, let 
\begin{equation}\label{sol_renewal}
	u(x)=\int_0^x f(x-y)W^{(q)}(\mathrm d y) + \alpha W^{(q)\prime}(x), \quad x>0.
\end{equation} 
Since $f$ is locally integrable and continuous, we have by Fubini, $U(x)=\int_0^x u(y)\mathrm d y + \alpha W^{(q)}(0)$. Further, recalling the smoothness properties of $W^{(q)}$ mentioned in Section \ref{sec:prel}, $u$ is continuous on $(0,\infty)$ as $f$ is continuous and $u$ is continuously differentiable if $\sigma>0$, cf. Lemma 2.4 in \cite{chazaletal} in combination with Lemma \ref{lem_prop_logconvextail}\ref{item_scale2ndderiv}. Also $u$ admits a Laplace transform since $f$ and $W^{(q)\prime}$ do so. Let $x_0:=\inf\{x>0:u(x)\geq 0\}$ with the usual convention $\inf\emptyset=\infty$. Note that $U$ being strongly quasi-convex is equivalent to $u(x)> 0$ for all $x>x_0$ or $x_0=\infty$.
We split the analysis up into two cases: (i)  $\alpha=0$ or  $\sigma>0$ and (ii) $\alpha<0$, $\sigma=0$ and $\int_0^1 \theta\Pi(\mathrm d\theta)<\infty$. 

\medskip

Consider the case $\alpha=0$ or  $\sigma>0$. We claim that $u$ is then the unique continuous (or continuously differentiable if $\sigma>0$) solution admitting a Laplace transform and satisfying
	\begin{equation}\label{renewal_fubini_cond}
	\int_0^{\infty} \mathrm e^{-\lambda x}  \int_0^{1}  \left|  u(x-y) -u(x) \right| \Pi(y,1]   \mathrm d y \mathrm d x < \infty, \quad \text{for $\lambda>0$ sufficiently large},
	\end{equation}
	to the following generalised renewal equation:
	\begin{equation}\label{genrenewaleq}
	\begin{split}
	\frac12{\sigma^2}u'(x) +   \gamma u(x) 
	= & f(x)
	+\int_0^{\infty} \left( u(x-y)   [ \overline\Pi(y) +q ] - u(x)\Pi(y,1] \right) \mathrm d y, \quad x>0,
	\end{split}
	\end{equation}
	with the understanding that $u(y)=0$ for $y<0$ and $\Pi(y,1]=0$ for $y>1$ and where in the case $\sigma>0$ we need to add the boundary condition $u(0):=\lim_{x\downarrow 0}u(x)=\frac{2\alpha}{\sigma^2}$. We call $f$ the forcing function in the generalised renewal equation \eqref{genrenewaleq}.
To show the {uniqueness}, let $v$ be a solution to \eqref{genrenewaleq} (with additional boundary condition if $\sigma>0$) that is continuous (or continuously differentiable if $\sigma>0$), admits a Laplace transform and satisfies \eqref{renewal_fubini_cond}. Then, for $\lambda>0$ sufficiently large,
		\begin{equation*}
		\begin{split}
		\int_0^{\infty} \mathrm e^{-\lambda x}  \int_0^{\infty}  & \left|   v(x-y)   [ \overline\Pi(y) +q ] - v(x)\Pi(y,1]    \right| \mathrm d y \mathrm d x \\
		\leq & 	\int_0^{\infty} \mathrm e^{-\lambda x}  \int_0^{1}  |   v(x-y) -v(x) | \Pi(y,1] \mathrm d y \mathrm d x  \\& + [ \overline\Pi(1) +q ] \int_0^{\infty} \mathrm e^{-\lambda x}  \int_0^{\infty}   |   v(x-y) |   \mathrm d y \mathrm d x
		<\infty.
		\end{split}
		\end{equation*}
Therefore we can use Fubini when taking Laplace transforms on both sides of \eqref{genrenewaleq}, to deduce for $\lambda>0$ sufficiently large,
		\begin{equation*}
		\begin{split}
		\tfrac12{\sigma^2} (\lambda \widehat v[\lambda] - v(0)) & + \gamma \widehat v[\lambda] \\
		 = & \widehat f[\lambda] +    \widehat v[\lambda]  \int_0^{\infty}  \left( \mathrm e^{-\lambda y}   [ \overline\Pi(y) +q ] -  \Pi(y,1]   \right)   \mathrm d y \\
		= & \widehat f[\lambda] + \widehat v[\lambda] \left( \int_0^{\infty}  \mathrm e^{-\lambda y}     [ \overline\Pi(y\vee 1) +q ] \mathrm d y
		+ \int_0^1  \left( \mathrm e^{-\lambda y}  - 1 \right)   \Pi(y,1]  \mathrm d y    \right) \\
		= & \widehat f[\lambda] + \widehat v[\lambda] \left( -\frac{\psi(\lambda)-q}\lambda  + \tfrac12{\sigma^2}  \lambda   + \gamma  \right),
		\end{split}
		\end{equation*}
		where for the last equality we used \eqref{repr_laplexp}.
		Hence
		\begin{equation*}
	 \widehat v[\lambda]  =  (\widehat f[\lambda] + \tfrac12{\sigma^2}v(0) ) \frac\lambda{\psi(\lambda)-q}=\widehat u[\lambda] \quad \text{for $\lambda>0$ sufficiently large},
		\end{equation*}
	where the second equality is due to \eqref{lapl_derivscale} and, if $\sigma>0$, $u(0)=\frac{2\alpha}{\sigma^2}=v(0)$, recall \eqref{derivscale_at0}, whereas $\alpha=0$ if $\sigma=0$.	 It follows that $v(x)=u(x)$, $x>0$, as both $v$ and $u$ are continuous.
By the previous arguments it also follows that $u$ solves \eqref{genrenewaleq} if it satisfies \eqref{renewal_fubini_cond}.
We  show next that $u$ indeed satisfies \eqref{renewal_fubini_cond}.
If $\int_0^1\theta\Pi(\mathrm d\theta)<\infty$ then \eqref{renewal_fubini_cond} trivially holds since then $\int_0^1 \Pi(y,1]\mathrm d y<\infty$ and $u$ admits a Laplace transform. Now assume instead $\int_0^1\theta\Pi(\mathrm d\theta)=\infty$. Then $u(0)=0$ if $\sigma=0$ since then $f(0)\in\mathbb R$ by assumption and $u(0)=\frac{2\alpha}{\sigma^2}$ if $\sigma>0$ as noted before. Further, $u$ has a density $u'$ on $(0,\infty)$ which, via Lemma 2.4 in \cite{chazaletal}, is given by
		\begin{equation*}
		u'(x)=
		\begin{cases}
		\int_0^x f'(x-y)W^{(q)\prime}(y)\mathrm d y +f(0)W^{(q)\prime}(x)& \text{if $\sigma=0$}, \\
		\int_0^x f(x-y)W^{(q)\prime\prime}(y)\mathrm d y + f(x)W^{(q)\prime}(0) + \alpha W^{(q)\prime\prime}(y) & \text{if $\sigma>0$},
		\end{cases}
		\end{equation*}
		where $f'$ denotes a density of $f$ which exists by assumption if $\sigma=0$.
		Hence by Tonelli Theorem, for $\lambda>0$ sufficiently large,
		\begin{equation*}
		\begin{split}
		\int_0^{\infty} & \mathrm e^{-\lambda x}  \int_0^{1}  \left|  u(x-y) -u(x) \right| \Pi(y,1]   \mathrm d y \mathrm d x \\
		\leq & \int_0^{\infty} \mathrm e^{-\lambda x}  \int_0^{1\wedge x}  \int_{x-y}^x |u'(z)| \mathrm d z \Pi(y,1]   \mathrm d y \mathrm d x + \int_0^{1} \mathrm e^{-\lambda x}  \int_x^{1}   |u(x)|  \Pi(y,1]   \mathrm d y \mathrm d x \\
		\leq & \int_0^{1} \int_0^{\infty} \int_z^{z+y} \mathrm e^{-\lambda x} \mathrm d x |u'(z)| \mathrm d z \Pi(y,1]   \mathrm d y + \int_0^{1}  \int_0^{y}   \mathrm e^{-\lambda x} |u(x)| \mathrm d x \Pi(y,1]   \mathrm d y  \\
		\leq & \frac1\lambda \int_0^\infty \mathrm e^{-\lambda z}|u'(z)|\mathrm d z \int_0^1  \left( 1 - \mathrm e^{-\lambda y}   \right)   \Pi(y,1]  \mathrm d y + \sup_{z\in[0,1]}|u(z)| \int_0^{1}  y \Pi(y,1]   \mathrm d y.
		\end{split}
		\end{equation*}
		So \eqref{renewal_fubini_cond} holds also when $\int_0^1\theta\Pi(\mathrm d\theta)=\infty$ since $u(0)\in\mathbb R$ and $u'$  admits a Laplace transform because $f$ does so and either  $f'$ does so by assumption if $\sigma=0$ or $W^{(q)\prime\prime}$  does so if $\sigma>0$ by Lemma \ref{lem_prop_logconvextail}\ref{item_scale2ndderiv}. Hence we now proved our claim about $u$ given by \eqref{sol_renewal} solving uniquely \eqref{genrenewaleq}.
Note also that for what we established so far we have not needed to use that $\frac{f(x)}{\overline\Pi(x+c)+q}$ is increasing.
		
Now we prove that $u(x)> 0$ for all $x>x_0$ when $x_0<\infty$, while still assuming that $\alpha=0$ or $\sigma>0$.
If $x_0=0$, then we must have that for each $\epsilon>0$ there exists $x\in(0,\epsilon)$ such that $f(x)\geq 0$ because if $\sigma=0$ then $\alpha=0$ and if $\sigma>0$ then $\alpha=0$ as well since $\alpha\leq 0$ by assumption and $\alpha<0$ implies $x_0>0$ as $W^{(q)}(0)=0$ and $W^{(q)\prime}(0)\in (0,\infty)$ by \eqref{derivscale_at0}. But then $f(x)> 0$ for all $x>0$ since $\frac{f(x)}{\overline\Pi(x+c)+q}$ is strictly increasing in $x$ and thus $u(x)> 0$ for all $x>0$ via \eqref{sol_renewal}.
Now assume instead that $x_0>0$. Then by continuity we must have $u(x_0)=0$ and, if $\sigma>0$, $u'(x_0)\geq 0$. Further, by using \eqref{genrenewaleq} twice, we get for $x>x_0$,
		\begin{equation}\label{shifted_renewal}
		\begin{split}
		\frac12{\sigma^2}u'(x) +   \gamma u(x) = & \frac12{\sigma^2}u'(x) +   \gamma u(x)  -  \frac{ \overline\Pi(x+c) +q}{ \overline\Pi(x_0+c) +q} \gamma u(x_0) \\
		=  &   \frac12{\sigma^2} \frac{ \overline\Pi(x+c) +q}{ \overline\Pi(x_0+c) +q} u'(x_0) +  f(x) -  \frac{ \overline\Pi(x+c) +q}{ \overline\Pi(x_0+c) +q} f(x_0)   \\
		&  + \int_{0}^{x_0}   u(z)  \left( [\overline\Pi(x-z) +q]  -  \frac{ \overline\Pi(x+c) +q}{ \overline\Pi(x_0+c) +q} [\overline\Pi(x_0-z) +q ] \right)    \mathrm d z  \\
		& +\int_{0}^{\infty}  \left(  u(x-y)\mathbf 1_{\{x-y\geq x_0\}} [ \overline\Pi(y) +q ]  - u(x)\Pi(y,1] \right)  \mathrm d y.
		\end{split}
		\end{equation}
		We see that $u_{x_0}(t):=u(t+x_0)$, $t>0$, is the unique continuous (or continuously differentiable if $\sigma>0$),  solution admitting a Laplace transform and satisfying \eqref{renewal_fubini_cond} (with $u=u_{x_0}$) to the generalised renewal equation of the form \eqref{genrenewaleq} with forcing function $g(t)$, with $t=x-x_0$,  given by the expression on the first two lines of the last equation in \eqref{shifted_renewal} and with, if $\sigma>0$, boundary condition $u_{x_0}(0):=\lim_{t\downarrow 0}u_{x_0}(t)=0$. Now $g$ is continuous, admits a Laplace transform (recall $x_0>0$),  $g(0):=\lim_{t\downarrow 0}g(t)=\frac12{\sigma^2}u'(x_0)\in\mathbb R$ and if $\int_0^1 \theta\Pi(\mathrm d\theta)=\infty$ and $\sigma=0$, then  $g$ has a density which admits a Laplace transform since $f$ does so in that case and $\overline\Pi$ has a negative density (which allows for a Tonelli argument). Note here that $|\int_{0}^{x_0}   u(z) \overline\Pi(x_0-z)\mathrm d z|<\infty$ because $u(x_0)=0$, $u'(\cdot)$ is bounded in a neighbourhood of $x_0$ and $\int_0^1\theta\overline\Pi(\theta)\mathrm d\theta<\infty$. By what we have proved about the solution and its uniqueness of an equation of the form \eqref{genrenewaleq}, we can conclude that $u_{x_0}(t)=\int_0^t g(t-y)W^{(q)}(\mathrm d y)$ for $t>0$. So $u(x)> 0$ for all $x>x_0$ follows once we show that $g(t)> 0$ for all $t>0$. But this is the case since $\frac{f(x)}{\overline\Pi(x+c)+q}$ is strictly increasing in $x$ by assumption, $\frac{\overline{\Pi}(x)+q}{\overline{\Pi}(x+\lambda)+q}$ is decreasing in $x>0$ for any $\lambda\geq 0$ by log-convexity of $\overline\Pi$, $c\geq 0$, $u'(x_0)\geq 0$ and $u(y)<0$ for $y\in(0,x_0)$ by definition of $x_0$.

\medskip
		
Finally, we consider the other case where $\alpha<0$, $\sigma=0$ and  $\int_0^1\theta\Pi(\mathrm d\theta)<\infty$.		
		Then, by \eqref{lapl_derivscale} and an integration by parts, $(\widehat{\overline\Pi}[\lambda]+q/\lambda)\frac\lambda{\psi(\lambda)-q}=\frac{p\lambda}{\psi(\lambda)-q}-1$ for $\lambda>0$ sufficiently large and thus we get by Laplace inversion, via \eqref{lapl_derivscale} and \eqref{derivscale_at0},
		\begin{equation}\label{integeq_Wqprime}
		\int_0^x \frac\alpha p[\overline{\Pi}(x-y)+q]W^{(q)}(\mathrm d y) = \alpha W^{(q)\prime}(x), \quad x>0.
		\end{equation}
		Consequently, $u(x)$ given by \eqref{sol_renewal} is the unique continuous solution admitting a Laplace transform to \eqref{genrenewaleq} (which is now an ordinary renewal equation) but with the forcing function given by $x\mapsto f(x)+\frac\alpha p[\overline{\Pi}(x)+q]$ (instead of $f$). In order to prove that $u(x)> 0$ for $x>x_0$ when $0\leq x_0<\infty$, a double application of \eqref{genrenewaleq} yields,
		\begin{equation*}
		\begin{split}
		\gamma u(x) = &    \gamma u(x) +  \frac{ \overline\Pi(x+c) +q}{ \overline\Pi(x_0+c) +q} \gamma u(x_0) -  \frac{ \overline\Pi(x+c) +q}{ \overline\Pi(x_0+c) +q} \gamma u(x_0) \\
		=  &   \frac{ \overline\Pi(x+c) +q}{ \overline\Pi(x_0+c) +q} p u(x_0) +   f(x) -  \frac{ \overline\Pi(x+c) +q}{ \overline\Pi(x_0+c) +q} f(x_0)  \\& +  \frac\alpha p \left( \overline{\Pi}(x)+q -  \frac{ \overline\Pi(x+c) +q}{ \overline\Pi(x_0+c) +q} [\overline{\Pi}(x_0)+q] \right)   \\
		&  + \int_{0}^{x_0}   u(z)  \left( [\overline\Pi(x-z) +q]  -  \frac{ \overline\Pi(x+c) +q}{ \overline\Pi(x_0+c) +q} [\overline\Pi(x_0-z) +q ] \right)    \mathrm d z  \\
		& +\int_{0}^{\infty}  \left(  u(x-y)\mathbf 1_{\{x-y\geq x_0\}} [ \overline\Pi(y) +q ]  - u(x)\Pi(y,1] \right)  \mathrm d y.
		\end{split}
		\end{equation*}
		Since $p>0$, $u(x_0)\geq 0$ and $\alpha<0$, we can follow the arguments of the first case in order to conclude that $u(x)> 0$ for $x>x_0$.
		\end{proof}


\section{The $(b,c,r)$-strategy and its shareholder value}\label{sec:value}

Fix $b\geq c\geq 0$, $r>0$ and assume $b>c$ in the case where $\sigma>0$ or $\Pi(0,\infty)=\infty$. We will now rigorously define the $(b,c,r)$-strategy, which recall was informally described in Section \ref{sec:intro}. In the case where $b>c$, we do this by using the solution to the Skorokhod problem where a path is reflected from above at $b$ and from below at $c$. To be precise, if $b>c$, then there exists a unique pair of stochastic processes $\widetilde D=\{\widetilde D_t:t\geq 0\}$ and $\widetilde C=\{\widetilde C_t:t\geq 0\}$ with increasing, right-continuous sample paths such that $X^{b,c}_t:=X_t-\widetilde D_t + \widetilde C_t\in[c,b]$ for all $t\geq 0$ and $\int_0^\infty \mathbf 1_{\{X^{b,c}_t<b\}}\mathrm d \widetilde D_t=\int_0^\infty \mathbf 1_{\{X^{b,c}_t>c\}}\mathrm d \widetilde C_t=0$, see e.g.~\cite{kruk_skorokhodmap}. If instead $b=c$,  $\sigma=0$ and $\Pi(0,\infty)=\infty$, then we are in the BV case and we can use the Jordan decomposition of a function of BV to construct $D$ and $C$. Namely, in that case we let $\widetilde D$, $\widetilde C$ be the unique pair of processes with increasing and right-continuous sample paths such that $X_t-\widetilde D_t+\widetilde C_t=b$ for all $t\geq 0$ and $\widetilde D_0=(X_0-b)\vee 0$, $\widetilde C_0=(b-X_0)\vee 0$.
In order to be able to stop the reflection at the appropriate time, we need to introduce the left-continuous modifications of $\widetilde D$ and $\widetilde C$ denoted by $\widehat D=\{\widehat D_t:t\geq 0\}$ and $\widehat C=\{\widehat C_t:t\geq 0\}$ respectively. That is, $\widehat D_t=\lim_{s\uparrow t}\widetilde D_s$ and  $\widehat C_t=\lim_{s\uparrow t}\widetilde C_s$ for $t>0$ with $\widehat D_0=\widehat C_0=0$. Next, let
\begin{equation*}
T^{b,c,r}=\inf\{t>0:X_t-\widehat D_t + \widehat C_t<-r\},
\end{equation*}
which will represent the time of ruin/bankruptcy associated with the $(b,c,r)$-strategy. Finally, let  $D_t^{b,c,r}:=\widehat D_{t\wedge T^{b,c,r}}$ and $C_t^{b,c,r}:=\widehat C_{t\wedge T^{b,c,r}}$, $t\geq 0$. The pair of processes $(D^{b,c,r},C^{b,c,r})=\{(D^{b,c,r}_t,C^{b,c,r}_t):t\geq 0\}$ forms the mathematical object representing the $(b,c,r)$-strategy with $D_t^{b,c,r}$ and $C_t^{b,c,r}$ standing for, respectively, the total paid out dividends and injected capital until time $t$ under the  $(b,c,r)$-strategy. We denote by $U_t^{b,c,r}:=X_t-D_t^{b,c,r}+C_t^{b,c,r}$ the (controlled) capital level at time $t$ under this strategy. Note that, by construction, $\lim_{s\downarrow t}U_s^{b,c,r}\geq c\geq 0$ for $t<T^{b,c,r}$ but we could have $U_t^{b,c,r}<0$ for $t<T^{b,c,r}$. Also note that $T^{b,c,r}=\inf\{t>0:\lim_{s\downarrow t}U_s^{b,c,r}<0\}$.

Now fix the penalty factors $1<\kappa_+\leq \kappa_-$ and the discount rate $q>0$. The shareholder value of the $(b,c,r)$-strategy, as a function of initial capital, is defined by
\begin{equation*}
	v_{b,c,r}(x) 
	= \mathbb E_x \left[ \int_0^{T^{b,c,r}} \mathrm e^{-q t} \mathrm d \left( D_t^{b,c,r}-\kappa_+ C_t^{b,c,r, +}-\kappa_- C_t^{b,c,r, -} \right) \right],
\end{equation*}
where we define $C_t^{b,c,r, -}=-\sum_{0\leq s< t} (U_s^{b,c,r}\wedge 0)\mathbf 1_{\{s<T^{b,c,r}\}}$ and $C_t^{b,c,r, +}=C_t^{b,c,r} - C_t^{b,c,r, -}$ for $t> 0$ and $C_t^{b,c,r, -}=C_t^{b,c,r, +}=0$. Note that $C_t^{b,c,r, -}$ consists of the capital injections that bring the capital level back up to $0$ (of which there are at most countably many), whereas the other capital injections are contained in $C_t^{b,c,r,+}$. Next, we provide an analytic representation for $v_{b,c,r}$ in terms of the scale function of $X$ and the operator $\mathcal A_q$ defined in \eqref{genfuncgen}. For this we need to introduce a few more pieces of notation.
For $x>0$ and $r\geq 0$ we define the functions $h(x)$ and $G_r(x)$ by
\begin{equation}\label{def_h_Gr}
\begin{split}
h(x):= & \gamma - \overline\Pi(1) - \int_1^x \overline\Pi(\theta) \mathrm d \theta -q x 
=  \mathcal A_q f_1(x)  \quad \text{with} \ f_1(x)=x\mathbf{1}_{\{x\geq0\}}, \\
G_r(x): = &  \kappa_- h(x+r) + (\kappa_+-\kappa_-) h(x).
\end{split}
\end{equation}
Note that if $\int_0^1 \theta\Pi(\mathrm d\theta)<\infty$, then with $p$ as in \eqref{drift_param},
\begin{equation}\label{h_specialcase}
h(x) = p - \int_0^x \overline\Pi(\theta) \mathrm d \theta  -q x, \quad x>0.
\end{equation}
Further, using \eqref{repr_laplexp} one can show that the Laplace transform of $h$ equals
\begin{equation}\label{lapl_h}
\int_0^\infty \mathrm e^{-\lambda x} h(x)\mathrm d x = \frac{\psi(\lambda)-q}{\lambda^2} - \frac12\sigma^2, \quad \lambda>0.
\end{equation} 
 We also define
 \begin{equation}\label{def_xh}
 x_h : = \inf\{ x>0: h(x)\leq 0\}.
 \end{equation}
 Note that $x_h\in[0,\infty)$ since $\lim_{x\to\infty}h(x)=-\infty$. If $\overline\Pi$ is continuous on $(0,\infty)$, then $h(\cdot)$ is differentiable on $(0,\infty)$ and, for $x>0$,
 \begin{equation}\label{hprime}
 	h'(x) = -\overline\Pi(x) - q = \mathcal A_q f_2(x) \quad \text{with} \quad  f_2(x)= \mathbf{1}_{\{x\geq0\}}.
 \end{equation}
For $x\in\mathbb R$, $r>0$ and $b\geq c\geq 0$, while assuming $b>c$ in the UBV case, we define,
\begin{equation}\label{function_definitionsr}
\begin{split}
f_{b,c,r}(x):= & \left( \kappa_- (x+r)+ \frac{\kappa_+ -1 - \int_c^b W^{(q)}(b-\mathrm d z)G_r(z)}{  \int_c^b W^{(q)}(b-\mathrm{d}z)h'(z+r)} \right) \mathbf{1}_{\{x+r\geq0\}} \\
& + (\kappa_+-\kappa_-)x\mathbf{1}_{\{x\geq0\}}, 
\\
\phi_{b,c,r}(x) := & f_{b,c,r}(x) -  \int_c^x W^{(q)}(x-z)\mathcal A_q f_{b,c,r}(z)\mathrm{d}z.
\end{split}
\end{equation}
By comparing Laplace transforms and using \eqref{def_scale}, \eqref{lapl_derivscale}  and \eqref{lapl_h} we see that, 
\begin{equation}\label{integ_eqs}
\begin{split}
	\int_0^x h(z) W^{(q)}(x-z)\mathrm d z = & x - \frac{\sigma^2}{2}W^{(q)}(x), \quad x\geq 0, \\
	\int_0^x h(z) W^{(q)}(x-\mathrm d z) = & 1 - \frac{\sigma^2}{2}W^{(q)\prime}(x), \quad x>0,
\end{split}
\end{equation}
which shows that $f_{b,c,r}(x)$ and $\phi_{b,c,r}(x)$  are in particular well-defined if $c=0$ and $b>0$.
In the BV case $f_{b,c,r}(x)$ and $\phi_{b,c,r}(x)$ are also well-defined when $b=c=0$ with the understanding that $G_r(0):=\lim_{x\downarrow 0}G_r(x)$.
Note that, as $W^{(q)}(x)=0$ for $x<0$, $\phi_{b,c,r}(x)$ is equal to $f_{b,c,r}(x)$ when $x<c$.

\begin{theorem}\label{lem_valuefunction}
Let $b\geq c\geq 0$, $r>0$ and assume $b>c$ in the case where $\sigma>0$ or $\Pi(0,\infty)=\infty$. Assume further $\overline\Pi$ is continuous on $(0,\infty)$. Then,
\begin{equation*}
v_{b,c,r}(x)=
\begin{cases}
\phi_{b,c,r}(x) & \text{if $x\leq b$}, \\
x-b+\phi_{b,c,r}(b) & \text{if $x> b$}.
\end{cases}
\end{equation*}
\end{theorem}
\begin{proof}[\textbf{Proof}]
As the L\'evy process $X$ is strong Markov, so is its doubly reflected version and thus so is the process $U^{b,c,r}$. If $X_0>b$ then a lump sum dividend payment of size $X_0-b$ is paid immediately which brings the capital back down to the level $b$. Hence by the strong Markov property, $v_{b,c,r}(x)=x-b+v_{b,c,r}(b)$ for $x>b$. So it remains to show that $v_{b,c,r}(x)=\phi_{b,c,r}(x)$ for $x\leq b$.
In order to do this, let us define,
\begin{equation*}
\widetilde f_{b,c,r}(x)=  x\left[ \kappa_-\mathbf{1}_{\{x\geq -r\}} +(\kappa_+-\kappa_-)\mathbf{1}_{\{x\geq 0\}}\right]+ (v_{b,c,r}(c)-\kappa_+c)\mathbf{1}_{\{x\geq -r\}}, \quad x\in\mathbb R.
\end{equation*}
We aim to show that $\widetilde f_{b,c,r}=f_{b,c,r}$. By \eqref{def_h_Gr} and \eqref{hprime}, for $z>0$,
\begin{equation}\label{gentildef}
\mathcal A_q \widetilde f_{b,c,r}(z)=(\kappa_+-\kappa_-)h(z) +\kappa_-h(z+r)
+(v_{b,c,r}(c)-\kappa_+c-\kappa_- r)h^\prime(z+r).
\end{equation}
If $X_0<-r$ then $T^{b,c,r}=0$. If $X_0\in(-r,0)$ then immediately a capital injection of size $-X_0$ with a multiplicative cost of $\kappa_-$ and an injection of size $c$ with a multiplicative cost of $\kappa_+$ is made. If $X_0\in[0,c)$ then immediately a capital injection of size $c-X_0$ is made with a multiplicative cost of $\kappa_+$. Hence, via the strong Markov property, $v_{b,c,r}(x)=\widetilde f_{b,c,r}(x)$ for $x\leq c$. If $X_0\in[c,b]$, then $U_t^{b,c,r}=X_t^b$, $D_t^{b,c,r}=X_t-X_t^b$ and $C_t^{b,c,r}=0$ for $t\in[0,S_{b,c})$, where $S_{b,c}$ was defined in \eqref{taus}. Hence by the strong Markov property, for $x\in[c,b]$,
\begin{equation}\label{valuefunc_above}
\begin{split}
v_{b,c,r}(x)
= & \mathbb E_x \left[  \int_0^{S_{b,c}} \mathrm e^{-qt} \mathrm d (X_t-X_t^b) \right]  + \mathbb E_x  \left[ \mathrm e^{-q S_{b,c}}  v_{b,c,r}(X^b_{S_{b,c}})  \right] \\
= & \frac{W^{(q)}(x-c)}{W^{(q)\prime}(b-c)} + \widetilde f_{b,c,r}(x) - \kappa_+\frac{W^{(q)}(x-c)}{W^{(q)\prime}(b-c)}
  \\
& +  \int_{c}^b  \mathcal A_q\widetilde f_{b,c,r}(z) \left[ \frac{W^{(q)}(x-c)}{W^{(q)\prime}(b-c)}  W^{(q)}(b-\mathrm dz) - W^{(q)}(x-z)\mathrm dz \right],
\end{split}
\end{equation}	
where for the second equality we used \eqref{value_barrierstrat} and \eqref{overshoot_refl} with $f=\widetilde f_{b,c,r}\in\mathcal D_{\mathcal A}$, which is applicable if $b>c$. However, if $b=c$, $\sigma=0$ and $\Pi(0,\infty)<\infty$, \eqref{valuefunc_above} still holds with the understanding, in case $b=c=0$, that $\mathcal A_q \widetilde f_{0,0.r}(0):=\lim_{x\downarrow 0}\mathcal A_q \widetilde f_{0,0,r}(x)$. Indeed, if $X_0=b=c$, then we know, from the form of a spectrally negative L\'evy process with $\sigma=0$ and $\Pi(0,\infty)<\infty$, that $X_t-X_t^b=p t$ for $t\in[0,S_{b,b})$, $S_{b,b}$ is exponentially distributed with parameter $\Pi(0,\infty)$ and $b-X^b_{S_{b,c}}$ has probability distribution $\frac{\Pi(\mathrm d z)}{\Pi(0,\infty)}$ and is independent of  $S_{b,b}$. It is then straightforward to check that the second equality in \eqref{valuefunc_above} still holds and we leave this computation to the reader. Next we need to find $v_{b,c,r}(c)$.
To this end, we assume first the BV case. Setting $x=c$ in \eqref{valuefunc_above}, we get via \eqref{gentildef},
\begin{multline*}
0 = \frac{W^{(q)}(0)}{W^{(q)\prime}(b-c)}\biggl( 1-\kappa_+ + \int_{c}^b  \biggl[ (\kappa_+-\kappa_-)h(z) +\kappa_-h(z+r) \\
+(v_{b,c,r}(c)-\kappa_+c-\kappa_- r)h^\prime(z+r)\biggr]W^{(q)}(b-\mathrm{d}z) \biggr).
\end{multline*}
As $W^{(q)}(0)>0$ and $W^{(q)\prime}(b-c)<\infty$ (recall \eqref{derivscale_at0}),
\begin{multline}\label{valuefunc_at_c}
 \lefteqn{v_{b,c,r}(c) = \kappa_+c +\kappa_-r} \\
+ \frac{\kappa_+-1-\kappa_- \int_c^b W^{(q)}(b-\mathrm{d}z)h(z+r)- (\kappa_+-\kappa_-) \int_c^b W^{(q)}(b-\mathrm{d}z)h(z) }{  \int_{c}^b h'(z+r) W^{(q)}(b-\mathrm dz) }.
\end{multline}
 When $X$ has paths of unbounded variation one can show that \eqref{valuefunc_at_c} still holds by using an approximation argument and this is done in the \hyperref[sec:appendix]{Appendix}. It follows that, for both the BV and UBV case, $\widetilde f_{b,c,r}= f_{b,c,r}$. As $\phi_{b,c,r}(x)=f_{b,c,r}(x)$ for $x\leq c$, we thus have shown that $v_{b,c,r}(x)=\phi_{b,c,r}(x)$ for $x\leq c$. Further, by combining  \eqref{gentildef}, \eqref{valuefunc_above} and \eqref{valuefunc_at_c} we conclude  that $v_{b,c,r}(x)=\phi_{b,c,r}(x)$ for $x\in[c,b]$. 
\end{proof}

\section{Choosing $(b,c,r)$}\label{sec:optimalbarriers}
Throughout this section it is assumed that $\overline\Pi(\cdot)$ is log-convex, $q>0$ and $1<\kappa_+\leq\kappa_-$. 
Define the set $\mathfrak B$ by
\begin{equation}\label{def_mathfrakB}
\mathfrak B =
\begin{cases}
(0,\infty) & \text{if $\sigma=0$}, \\
\{b>0: \frac12\sigma^2 \kappa_+ W^{(q)\prime}(b) < 1 \} & \text{if $\sigma>0$}.
\end{cases}
\end{equation}
By Lemma \ref{lem_prop_logconvextail}\ref{item_loeffenrenaud} and \eqref{derivscale_at0}, $\mathfrak B$ is always an open interval. Recalling the definition of $h$ and $x_h$ in \eqref{def_h_Gr} and \eqref{def_xh} and recalling \eqref{h_specialcase} and that $p>0$ in the BV case , we have that if $\sigma=0$ or $\int_0^1\theta\Pi(\mathrm d\theta)=\infty$, then $x_h>0$. On the other hand, if $\sigma>0$ and $\int_0^1\theta\Pi(\mathrm d\theta)<\infty$, then $h(0)=p$ and thus $x_h=0$ if and only if $p\leq 0$. But if $\sigma>0$ and $\int_0^1\theta\Pi(\mathrm d\theta)<\infty$, then $W^{(q)\prime\prime}$ is increasing on $(0,\infty)$ by Lemma \ref{lem_prop_logconvextail}\ref{item_loeffenrenaud}  and so if in addition $p\leq 0$ then $W^{(q)\prime\prime}(x)\geq 0$ for $x>0$ by Lemma \ref{lem_prop_logconvextail}\ref{item_scale2ndderiv}, which implies that $\mathfrak B=\emptyset$ by \eqref{derivscale_at0} and $\kappa_+>1$. So we conclude that if $\mathfrak B$ is nonempty, then $x_h>0$. We will later see that if $\mathfrak B$ is nonempty, then a $(b,c,r)$-strategy is optimal (as opposed to a pure dividend barrier strategy). In the rest of this section, under the assumption $\mathfrak B\neq\emptyset$, we select the parameters $b,c,r$ that (should) lead to the best $(b,c,r)$-strategy, proving various results that we need later on along the way. Note that given the expression for $v_{b,c,r}(x)$ in Theorem \ref{lem_valuefunction},
it makes sense to choose $(b,c,r)$ such that
$v_{b,c,r}(0)=f_{b,c,r}(0)$ is maximised.

\subsection{Optimal $r$ given $(b,c)$}
Fix $b\in\mathfrak B$ and $c\in[0,b]$. By looking at $\partial f_{b,c,r}(0)/\partial r$, it makes sense to pick the ruin level to be
\begin{equation}\label{def_rstar}
r_*(b,c):= \inf \left\{ r>0: \int_c^b W^{(q)}(b-\mathrm d z)G_r(z)\leq \kappa_+-1 \right\}.
\end{equation}
Note that $r_*(b,c)\in[0,\infty)$ since $\lim_{r\to\infty} \int_c^b W^{(q)}(b-\mathrm d z)G_r(z)=-\infty$ unless we are in the UBV case and $c=b$ in which case clearly $r_*(b,b)=0$. In the next lemma we derive some properties of $r_*(b,c)$.
\begin{lemma}\label{lem_rstar}
	The following holds for $b\in\mathfrak B$.
	\begin{enumerate}[label=(\roman*),ref=(\roman*)]
		\item\label{item_rstarpos}	There exists $\bar c(b)\in(0,b]\cap(0,x_h)$ such that $r_*(b,c)>0$ for $c\in[0,\bar c(b))$ and $r_*(b,c)=0$ for $c\in(\bar c(b),b]$. Moreover, $r_*(b,\bar c(b))=0$ if $\bar c(b)<b$ and if $r_*(b,c)>0$, then  $\int_c^b W^{(q)}(b-\mathrm d z)G_{r_*(b,c)}(z)= \kappa_+-1$.
		
		\item\label{item_bound_rstar} For $c\in[0,b]$, we have $r_*(b,c)\in[0,x_h)$.
		
		\item\label{item_diff_rstar} For
\[c\in \begin{cases} (0,\bar c(b)) & \text{if $\int_0^1\theta\Pi(\mathrm d\theta)=\infty$ and $\kappa_+<\kappa_-$,} \\ [0,\bar c(b)) & \text{if $\int_0^1\theta\Pi(\mathrm d\theta)<\infty$ or $\kappa_+=\kappa_-$,}\end{cases}\] the partial derivatives $\frac{\partial}{\partial b} r_*(b,c)$ and $\frac{\partial}{\partial c} r_*(b,c)$ exist, are continuous and are given by
		\begin{equation*}
		\begin{split}
		\frac{\partial}{\partial c} r_*(b,c) = &  \frac{ -W^{(q)\prime}(b-c) G_{r_*(b,c)}(c)}{ -\kappa_- \int_c^b W^{(q)}(b-\mathrm{d}z)h'(z+r_*(b,c)) } , \\
		\frac{\partial}{\partial b} r_*(b,c) = & \frac{ \int_c^b W^{(q)}(b-\mathrm{d}z)G'_{r_*(b,c)}(z) + G_{r_*(b,c)}(c)W^{(q)\prime}(b-c) }{ -\kappa_- \int_c^b W^{(q)}(b-\mathrm{d}z)h'(z+r_*(b,c))  }. \\
		\end{split}
		\end{equation*}
		Moreover, the mapping $(b,c)\to r_*(b,c)$ is continuous on $\{(b,c):b\in\mathfrak B, c\in[0,b]\}$. 
		
	\end{enumerate}		
\end{lemma}
\begin{proof}[\textbf{Proof}]
	\ref{item_rstarpos}. Let
	\begin{equation*}
	\zeta(c):=\kappa_+ -1 - \int_c^b W^{(q)}(b-\mathrm d z)G_0(z) = \kappa_+ -1 - \kappa_+ \int_c^b W^{(q)}(b-\mathrm d z)h(z), \quad c\in [0,b].
	\end{equation*}
We have $\frac{\partial}{\partial r} G_r(z)=\kappa_-h'(z+r)=-\kappa_-(\overline\Pi(z+r)+q)$, so $G_r(z)$ is decreasing in $r$ for any $z>0$. Hence we have $r_*(b,c)>0$ if and only if $\zeta(c)< 0$,
in which case $\int_c^b W^{(q)}(b-\mathrm d z)G_{r_*(b,c)}(z)= \kappa_+-1$, and $r_*(b,c)=0$ if and only if $\zeta(c)\geq 0$.
The function $\zeta$ is continuous on $[0,b]$ and $\zeta'(c)=\kappa_+  h(c) W^{(q)\prime}(b-c)$, $c\in(0,b)$. This means, since $h'(\cdot)<0$ and $W^{(q)\prime}(\cdot)>0$ on $(0,\infty)$, that $\zeta$ is strongly quasi-concave on $(0,b)$. Further, by \eqref{integ_eqs},  $\zeta(0) = -1 + \kappa_+ \frac{\sigma^2}{2}W^{(q)\prime}(b)<0$ as $b\in\mathfrak B$.
In the UBV case $\zeta(b)=\kappa_+ -1>0$ and thus, by quasi-concavity and $\zeta(0)<0$, there exists $\bar c(b)\in(0,b)$ such that $\zeta(c)<0$ for $c\in[0,\bar c(b)]$, $\zeta(c)\geq 0$ for $c\in(\bar c(b),b]$ and $\zeta'(\bar c(b))>0$, the latter implying that $h(\bar c(b))>0$, i.e. $\bar c(b)<x_h$. This proves item \ref{item_rstarpos} in the UBV case.
In the BV case, if $b\geq x_h$, then $\zeta(b)=\kappa_+ -1-\kappa_+ h(b)W^{(q)}(0)\geq \kappa_+-1>0$ and so \ref{item_rstarpos} follows in this case as well. On the other hand, if $b<x_h$ in the BV case, then $\lim_{c\uparrow b}\zeta'(c)>0$ and so by strong quasi-concavity $\zeta$ is strictly increasing on $(0,b)$. This implies that there exists $\bar c(b)\in(0,b]$ such that $\zeta(c)<0$ for $c\in[0,\bar c(b))$ and $\zeta(c)\geq 0$ for $c\in(\bar c(b),b]$ and $\zeta(\bar c(b))=0$ if $\bar c(b)<b$.
	
\ref{item_bound_rstar}. Recall $x_h>0$ unless $\mathfrak B=\emptyset$. Thus, since by assumption $b\in\mathfrak B$, we must have $x_h>0$. Assume that $r\geq x_h$. Then for $z\geq x_h$, $G_r(z) = \kappa_- (h(z+r)-h(z)) +  \kappa_+ h(z)\leq 0$ since $h$ is decreasing. On the other hand,
for $z\in(0,x_h)$, we have $G_r(z) = \kappa_- h(z+r) + (\kappa_+-\kappa_-) h(z)\leq 0$ since $\kappa_+\leq\kappa_-$ and $r\geq x_h$. Hence $\int_c^b W^{(q)}(b-\mathrm d z)G_{r}(z)\leq 0<\kappa_+-1$ if $r\geq x_h$.
By item \ref{item_rstarpos} we can conclude now that $r_*(b,c)<x_h$ if $r_*(b,c)>0$.
	
\ref{item_diff_rstar}.  The claim about the partial derivatives follows from the implicit function theorem as $\frac{\partial}{\partial r} \int_c^b W^{(q)}(b-\mathrm d z)G_r(z)|_{r=r_*(b,c)}<0$ for $b\in\mathfrak B$, $c\in[0,\bar c(b))$ and the functions
	$\frac{\partial}{\partial b} \int_c^b W^{(q)}(b-\mathrm d z)G_r(z)$, $\frac{\partial}{\partial c} \int_c^b W^{(q)}(b-\mathrm d z)G_r(z)$ exist and are continuous for $b\in\mathfrak B$,
$c\in \begin{cases} (0,\bar c(b)) & \text{if $\int_0^1\theta\Pi(\mathrm d\theta)=\infty$ or $\kappa_+<\kappa_-$} \\ [0,\bar c(b)) & \text{if $\int_0^1\theta\Pi(\mathrm d\theta)<\infty$ and $\kappa_+=\kappa_-$}\end{cases}$
and $r>0$.
	
For the continuity claim of the mapping $(b,c)\to r_*(b,c)$, let $S:=\{(b,c):b\in\mathfrak B, c\in[0,b]\}$. Since $(b,c,r)\mapsto\int_c^b W^{(q)}(b-\mathrm d z)G_r(z)$ is continuous on $S\times[0,\infty)$, it follows by the Heine-Cantor theorem that for $(b,c)\in S$ and a sequence $(c_n,b_n)$ in $S$ such that $\lim_{n\to\infty}(b_n,c_n)=(b,c)$, $\int_{c_n}^{b_n} W^{(q)}(b_n-\mathrm d z)G_r(z)$ converges to $\int_c^b W^{(q)}(b-\mathrm d z)G_r(z)$ uniformly in $r\in[0,x_h]$. Note that
$\int_c^b W^{(q)}(b-\mathrm d z)G_r(z) \begin{cases} >\kappa_+-1 & \text{for  $r\in(0,r_*(b,c))$} \\ <\kappa_+-1 & \text{for $r>r_*(b,c)$} \end{cases}$   because $G_r(\cdot)$ is strictly decreasing in $r$ and
observe that $r_*(\cdot,\cdot)<x_h$ on $S$ by item \ref{item_bound_rstar}. It is then straightforward to show that $r_*(b_n,c_n)\to r_*(b,c)$.
\end{proof}

From the expression of the value function and the definition of $r_*(b,c)$, $f_{b,c,r_*(b,c)}(0)=\kappa_- r_*(b,c)$ if $r_*(b,c)>0$ and $f_{b,c,r_*(b,c)}(0)<0$ if $r_*(b,c)=0$. This suggests that in the next step we should maximise $r_*(b,c)$.

\subsection{Choosing $c$ given $b$}

Fix $b\in\mathfrak B$. By considering $\frac{\partial}{\partial c}r_*(b,c)$ for $c\in(0,\bar c(b))$ as expressed in  Lemma \ref{lem_rstar}\ref{item_diff_rstar}, we can
can expect that it is optimal to choose the capital injections level and the associated ruin level as
\begin{equation}\label{def_cstar}
\begin{split}
c_*(b): = & \inf\{c\in (0,\bar c(b)): G_{r_*(b,c)}(c)>0\}, \\
r_*(b): = & r_*(b,c_*(b)),
\end{split}
\end{equation}
where $\bar c(b)$ is as in Lemma \ref{lem_rstar}\ref{item_rstarpos}. The following lemma provides some properties of $c_*(\cdot)$ and $r_*(\cdot)$.

\begin{lemma}\label{lem_cstar}
	The following holds for $b\in\mathfrak B$.
	\begin{enumerate}[label=(\roman*),ref=(\roman*)]
		\item\label{item_Gr_quasiconc} For any $r\geq 0$,  $x\mapsto G_r(x)$ is strongly quasi-concave on $(0,\infty)$ and if $\lim_{x\downarrow 0}G_r'(x)=0$, then $G_r(\cdot)$ is strongly decreasing on  $(0,\infty)$.
		
		\item\label{item_cstar_bound}  $c_*(b)\in[0,\bar c(b))$ and consequently $r_*(b)>0$.
		\item\label{item_comonoton} We have the following co-monotonicity property of $(r_*(b),c_*(b))$ where $b,b'\in\mathfrak B$:
		\begin{itemize}
			\item[(a)] If $c_*(b)>c_*(b')$, then $r_*(b)>r_*(b')$.
			\item[(b)] If $r_*(b)>r_*(b')$, then $c_*(b)>c_*(b')$ or $c_*(b)=c_*(b')=0$.
		\end{itemize}
		
		\item\label{item_cis0?} If $\kappa_+=\kappa_-$, then $c_*(b)=0$, whereas if $\kappa_+<\kappa_-$ and $\int_0^1\theta\Pi(\mathrm d\theta)=\infty$, then $c_*(b)>0$.
		
		\item\label{item_bound_rc} We have the bound  $r_*(b)+c_*(b)< x_h$.
		
		\item\label{item_contdiff_cstar} The map $b\mapsto c_*(b)$ is continuous on $\mathfrak B$ and continuously differentiable on $\{b\in\mathfrak B:c_*(b)>0\}$. Consequently, the same holds for the map $b\mapsto r_*(b)$ by Lemma \ref{lem_rstar}\ref{item_diff_rstar}.
	\end{enumerate}	
\end{lemma}
\begin{proof}[\textbf{Proof}]
	\ref{item_Gr_quasiconc}. If $\Pi\equiv 0$ or $r=0$ or $\kappa_+=\kappa_-$, then $G_r'(x)<0$  for $x>0$ and so $G_r$ is  strongly quasi-concave on $(0,\infty)$. Otherwise, $x\mapsto  \frac{h'(x)}{h'(x+r)}$ is strictly positive and strictly decreasing by Lemma \ref{lem_prop_logconvextail}\ref{item_ratiolevymeas} on $(0,\infty)$ and so $\frac{G'_r(x)}{-{h'(x+r)}}= (\kappa_--\kappa_+) \frac{h'(x)}{h'(x+r)} - \kappa_-$ is strictly decreasing for $x>0$, which, in combination with $h'<0$,  implies \ref{item_Gr_quasiconc}. 
	
	\ref{item_cstar_bound}. Suppose by contradiction that $G_{r_*(b,c)}(c)\leq 0$ for all $c\in(0,\bar c(b))$.  Then by Lemma \ref{lem_rstar}, $r_*(b,\bar c(b))=\lim_{c\uparrow \bar c(b)}r_*(b,c)\geq r_*(b,0)>0$ and $G_{r_*(b,\bar c(b))}(\bar c(b))\leq 0$. But $r_*(b,\bar c(b))=0$ if $\bar c(b)<b$ by Lemma \ref{lem_rstar}\ref{item_rstarpos} and
	if $\bar c(b)=b$ then $\int_b^b W^{(q)}(b-\mathrm d z)G_{r_*(b,b)}(z)=W^{(q)}(0)G_{r_*(b,b)}(b)\leq 0$ which also implies $r_*(b,\bar c(b))=0$ by Lemma \ref{lem_rstar}\ref{item_rstarpos}. This forms a contradiction. Consequently, $c_*(b)<\bar c(b)$ and thus $r_*(b)>0$ by Lemma \ref{lem_rstar}\ref{item_rstarpos}.
	
	\ref{item_comonoton}. Follows immediately from the definition of $c_*(b)$ and $G_r(x)$ being strictly decreasing in $r$ for any $x>0$.
	
	\ref{item_cis0?}. For the first claim, assume $\kappa_+=\kappa_-$. Then $\lim_{x\downarrow 0}G_{r_*(b)}(x)=\kappa_+ h(r_*(b))>0$ since $r_*(b)<x_h$ by Lemma \ref{lem_rstar}\ref{item_bound_rstar}. Hence $c_*(b)=0$ by definition of $c_*(b)$. The second claims follows since $\lim_{x\downarrow 0}G_r(x)=-\infty$ for $r>0$ if  $\kappa_+<\kappa_-$ and $\int_0^1\theta\Pi(\mathrm d\theta)=\infty$.
	
	\ref{item_bound_rc}.
	By item \ref{item_cis0?} we can assume $\kappa_+<\kappa_-$ without loss of generality since $r_*(b)<x_h$ by Lemma \ref{lem_rstar}\ref{item_bound_rstar}. Let $0<r<x_h$. For $x\geq x_h$, since $h$ is strictly decreasing, $G_r(x)=\kappa_-(h(x+r)-h(x)) + \kappa_+ h(x)<\kappa_+ h(x)\leq 0$. For $x\in(x_h-r,x_h)$, $h(x)>0$ and $h(x+r)<0$ and so $G_r(x)<0$. Further, $G_r(x_h-r)<0$ since we assumed $\kappa_+<\kappa_-$. So $G_r(x)<0$ for $x\geq x_h-r$. In particular, $G_{r_*(b)}(x)<0$ for $x\geq x_h-r_*(b)$. As $G_{r_*(b)}(c_*(b))\geq 0$ by definition of $c_*(b)$ and item \ref{item_cstar_bound}, $c_*(b)<x_h-r_*(b)$.
	
	\ref{item_contdiff_cstar}.
	Assume that $b\in\mathfrak B$ and $(b_n)$ is a sequence in $\mathfrak B$ converging to $b$. Let $\epsilon\in(0,b-c_*(b))$. By definition of $c_*(b)$, there exists $0<\delta_1<\delta_2$ such that $[\delta_1,\delta_2]\in(c_*(b),c_*(b)+\epsilon)$ and $G_{r_*(b,c)}(c)>0$ for $c\in[\delta_1,\delta_2]$.
	Let $\delta>0$ be small enough such that $[b-\delta,b+\delta]\subset\mathfrak B$ and $b-\delta\geq c_*(b)+\epsilon$. By uniform continuity of $(b',c)\mapsto G_{r_*(b',c)}(c)$ on $[b-\delta,b+\delta]\times [\delta_1,\delta_2]$ with $\delta=\frac{b-c_*(b)-\epsilon}2$ (which is a consequence of the Heine-Cantor theorem),
	we deduce that $G_{r_*(b_n,c)}(c)>0$ for all $c\in[\delta_1,\delta_2]$ and for all $n$ sufficiently large. Hence $c_*(b_n)\leq c_*(b)+\epsilon$ for all $n$ sufficiently large and thus $\limsup_{n\to\infty}c_*(b_n)\leq c_*(b)$ as $\epsilon$ can be chosen arbitrarily small.
For the continuity of $c_*(b)$ it remains to show that $\liminf_{n\to\infty}c_*(b_n)\geq c_*(b)$ if $c_*(b)>0$. To this end, assume $c_*(b)>0$.  Suppose there exists $c\in(0,c_*(b)]$ such that $G_{r_*(b,c)}(c)=0$ and $\frac{\mathrm d}{\mathrm d c}G_{r_*(b,c)}(c)\leq 0$. Then by Lemma \ref{lem_rstar}\ref{item_diff_rstar} we have $G_{r_*(b,c)}'(c)=\frac{\mathrm d}{\mathrm d c}G_{r_*(b,c)}(c)\leq 0$  and so by item \ref{item_Gr_quasiconc}, $G_{r_*(b,c)}(x)<G_{r_*(b,c)}(c)=0$ for all $x>c$. This implies that $\int_{c}^b W^{(q)}(b-\mathrm d z)G_{r_*(b,c)}(z)< 0< \kappa_+-1$. This forms a contradiction as $r_*(b,c)>0$ (see Lemma \ref{lem_rstar}). Hence $G_{r_*(b,c)}(c)<0$ for all $c\in(0,c_*(b))$ and $G_{r_*(b)}'(c_*(b))> 0$. Let $\epsilon\in(0,c_*(b))$, $\eta\in(0,c_*(b)-\epsilon)$ and $\tilde\delta>0$ be small enough such that $[b-\tilde\delta,b+\tilde\delta]\subset\mathfrak B$ and $b-\tilde\delta\geq c_*(b)$. By uniform continuity of $(b',c)\mapsto G_{r_*(b',c)}(c)$ on $[b-\tilde\delta,b+\tilde\delta]\times [\eta,c_*(b)-\epsilon]$, we have $G_{r_*(b_n,c)}(c)<0$ for all $c\in[\eta,c_*(b)-\epsilon]$ for all $n$ sufficiently large. Since $\epsilon$ and $\eta$ can be chosen arbitrarily small,  we have $\liminf_{n\to\infty}c_*(b_n)\geq c_*(b)$ or $\lim_{n\to\infty} c_*(b_n)=0$. We argue by contradiction to rule out the latter case. Assume $\lim_{n\to\infty} c_*(b_n)=0$. Then by Lemma \ref{lem_rstar}, $\lim_{n\to\infty}r_*(b_n,c_*(b_n)) = r_*(b,0)>0$ and so, with $G_r(0):=\lim_{x\downarrow 0}G_r(x)$, $0\leq \lim_{n\to\infty}G_{r_*(b_n,c_*(b_n))}(c_*(b_n)) = G_{r_*(b,0)}(0)$ since  $G_{r_*(b_n,c_*(b_n))}(c_*(b_n))\geq 0$ by definition of $c_*(b_n)$. But $G_{r_*(b,0)}(0)=-\infty$ if $\int_0^1\theta\Pi(\mathrm d\theta)=\infty$  (note $\kappa_+<\kappa_-$ as otherwise $c_*(b)=0$ by item \ref{item_bound_rc}) and if $\int_0^1\theta\Pi(\mathrm d\theta)<\infty$, then either $c_*(b)=0$ or $G_{r_*(b,0)}(0)=0$ and $\frac{\partial}{\partial c}G_{r_*(b,c)}(c)|_{c=0}\leq 0$ in which case we can follow the argument from earlier in the proof of this item to form a contradiction with $r_*(b,0)>0$.
	
	For the differentiability statement, let $b\in\mathfrak B$ such that $c_*(b)>0$. Then $G_{r_*(b)}(c_*(b))=0$ and, as shown earlier, $\frac{\mathrm\partial}{\mathrm\partial c}G_{r_*(b,c)}(c)|_{c=c_*(b)} =G_{r_*(b)}'(c_*(b))> 0$. By the implicit function theorem
	there exists a non-empty open set $B$ that lies in the open (as $c_*(\cdot)$ is continuous) set $\{b'\in \mathfrak B:c_*(b')>0\}$ such that $b\in B$ and for all $b'\in B$ there exists a unique solution $\tilde c(b')>0$ to $G_{r_*(b',c)}(c)=0$ and moreover $\tilde c(\cdot)$ is continuously differentiable on $B$. Since $G_{r_*(b',c_*(b'))}(c_*(b'))=0$ for $b'\in B$, it follows that $c_*(b')=\tilde c(b')$ for $b'\in B$. We can thus conclude that $c_*(\cdot)$ is continuously differentiable on $\{b\in\mathfrak B:c_*(b)>0\}$.
\end{proof}

In the next proposition we prove that $c_*(b)$ is the unique local maximiser of $r_*(b,\cdot)$.
\begin{proposition}\label{prop_quasiconc_for_c}
	For $b\in\mathfrak B$, the function $c\mapsto r_*(b,c)$ is strictly quasi-concave on $(0,\bar c(b))$. 
\end{proposition}
\begin{proof}[\textbf{Proof}]
To shorten the notation, denote $r(c):=r_*(b,c)$. Suppose $r(\cdot)$ is not quasi-concave on  $(0,\bar c(b))$. Then there exists $0<c_1<c_2<c_3<\bar c(b)$ such that $\min\{r(c_1),r(c_3)\}>r(c_2)$. We can choose $c_2$ to be a local minimiser of $r(\cdot)$. By Lemma \ref{lem_rstar}\ref{item_diff_rstar}, this means $G_{r(c_2)}(c_2)=0$ but $c_2\neq c_*(b)$ since $c_*(b)$ is a strict local maximiser because $G'_{r(c_*(b))}(c_*(b))>0$ if $c_*(b)>0$ as shown in the proof of Lemma \ref{lem_cstar}\ref{item_contdiff_cstar}. It then follows, by Lemma \ref{lem_cstar}\ref{item_Gr_quasiconc}, that $G_{r(c_2)}(x)\leq 0$ for all $x\geq c_2$. In particular, $G_{r(c_2)}(c_3)\leq 0$.
Next we argue that we can choose $c_3$ to be a local maximiser of $r(\cdot)$. For this we need to show that $r(\cdot)$ is not an increasing function on $(c_2,\bar c(b))$. This is obvious if $r(\bar c(b))=0$. On the other hand, if $r(\bar c(b))>0$ then $\bar c(b)=b$ by Lemma \ref{lem_rstar}\ref{item_rstarpos}, which implies, by definition of $r(\cdot)=r_*(b,\cdot)$, that $W^{(q)}(0)G_{r(b)}(b)=\kappa_+-1>0$. Hence $G_{r(\bar c(b))}(\bar c(b))=G_{r(b)}(b)>0$ and so $r'(\bar c(b)-\epsilon)<0$ for all $\epsilon>0$ sufficiently small  by Lemma \ref{lem_rstar}\ref{item_diff_rstar}.
Therefore we can choose $c_3$ to be a local maximiser of $r(\cdot)$ yielding $G_{r(c_3)}(c_3)=0$ by Lemma \ref{lem_rstar}\ref{item_diff_rstar}.
But since $G_r(x)$ is strictly decreasing in $r$ for any $x>0$ and $r(c_3)>r(c_2)$, $G_{r(c_3)}(c_3)<G_{r(c_2)}(c_3)\leq 0$, which forms a contradiction. Hence  $r(\cdot)$ is quasi-concave on  $(0,\bar c(b))$. To show that it is strictly quasi-concave, suppose it were not. Then by quasi-concavity, there exists $0<c_1<c_2<\bar c(b)$ such that $r(\cdot)$ is constant, say equal to $\bar r$, on $[c_1,c_2]$ and thus $r'(c)=0$ for $c\in[c_1,c_2]$. But then $G_{\bar r}(c)=G_{r(c)}(c)=0$ for $c\in [c_1,c_2]$ which contradicts the strong quasi-concavity of $G_{\bar r}(\cdot)$ (cf. Lemma \ref{lem_cstar}\ref{item_Gr_quasiconc}).
\end{proof}

\subsection{Choosing $b$}

For $x\in\mathbb R$, $c\geq 0$ and $r>0$, we introduce the following notation
\begin{equation}\label{notation_simplif}
\begin{split}
f_r(x) := & \kappa_- (x+r)\mathbf 1_{\{x+r\geq 0\}} + (\kappa_+-\kappa_-)x\mathbf 1_{\{ x\geq 0\}}, \\
\phi_{c,r}(x) := & f_r(x)-\int_c^x W^{(q)}(x-z)G_r(z)\mathrm d z,
\end{split}
\end{equation}
where $G_r(\cdot)$ was defined in \eqref{def_h_Gr}.
Note that by Lemma \ref{lem_rstar}, $f_{b,c,r_*(b,c)}=f_{r_*(b,c)}$ and $\phi_{b,c,r_*(b,c)}=\phi_{c,r_*(b,c)}$ for $b\in\mathfrak B$ and $c\in[0,\bar c(b))$. 
We can calculate for $b\in\mathfrak B$ and $x>c_*(b)$, see Lemma 2.4 in \cite{chazaletal},
\begin{equation}\label{repr_phi_derivs}
\begin{split}
\phi'_{c_*(b),r_*(b)}(x) = & \kappa_+ - \int_{0}^{x-c_*(b)} G'_{r_*(b)}(x-z) W^{(q)}(z)\mathrm d z - G_{r_*(b)}(c_*(b))W^{(q)}(x-c_*(b)), \\
\phi''_{c_*(b),r_*(b)}(x) = &  - \int_{0}^{x-c_*(b)} G'_{r_*(b)}(x-z) W^{(q)}(\mathrm d z) - G_{r_*(b)}(c_*(b))W^{(q)\prime}(x-c_*(b)).
\end{split}
\end{equation}

In the next two lemmas we provide a monotonicity property for $\phi'_{c_*(b),r_*(b)}(\cdot)$ on $(c_*(b),\infty)$ and for $r_*(\cdot)$ and $c_*(\cdot)$ on $\mathfrak B$.
\begin{lemma}\label{lem_phiprimequasiconvex}
	The following holds for $b\in\mathfrak B$.
	\begin{itemize}
		\item[(i)] If $\kappa_+<\kappa_-$ or $\sigma>0$ or $\int_0^1\theta\Pi(\mathrm d\theta)<\infty$, then $x\mapsto\phi'_{c_*(b),r_*(b)}(x)$ is strongly quasi-convex on $(c_*(b),\infty)$.
		
		\item[(ii)] If $\kappa_+=\kappa_-$ and $\sigma=0$ and $\int_0^1\theta\Pi(\mathrm d\theta)=\infty$, then $c_*(b)=0$ and there exist $c_*(b)<\underline b\leq \bar b$ such that $\phi'_{c_*(b),r_*(b)}(\cdot)$ is strongly decreasing on $(c_*(b),\underline b)$, strongly increasing on $(\bar b,\infty)$ and constant on $[\underline b,\bar b]$.
		
	\end{itemize}	
\end{lemma}
\begin{proof}[\textbf{Proof}]
	(i). Given \eqref{repr_phi_derivs}, let us write
\[U(x):= - \int_{0}^{x} G'_{r_*(b)}(x+c_*(b)-z) W^{(q)}(z)\mathrm d z - G_{r_*(b)}(c_*(b)) W^{(q)}(x),\quad x>0.\]
We are done if we show that $U$ is strongly quasi-convex on $(0,\infty)$. Assume first $\Pi\neq 0$ and let \[f(x)=-G'_{r_*(b)}(x+c_*(b))\quad \text{and} \quad \alpha=- G_{r_*(b)}(c_*(b)).\] Then we have
	\begin{equation*}
	\frac{f(x)}{\overline{\Pi}(x+c_*(b))+q} = \kappa_-\frac{\overline{\Pi}(x+c_*(b)+r_*(b))+q}{\overline{\Pi}(x+c_*(b))+q} + \kappa_+-\kappa_-
	\end{equation*}
	is strictly increasing for $x>0$ by Lemma \ref{lem_prop_logconvextail}\ref{item_ratiolevymeas} as $r_*(b)>0$. Also, $f$ is continuous and admits a Laplace transform since if $\int_0^1\theta\Pi(\mathrm d\theta)=\infty$ then $c_*(b)>0$ or $\kappa_+=\kappa_-$ by Lemma \ref{lem_cstar}\ref{item_cis0?}. Further, if $\int_0^1\theta\Pi(\mathrm d\theta)=\infty$ and $\sigma=0$, then by assumption $\kappa_+<\kappa_-$ and so we know $c_*(b)>0$ and thus $\alpha=0$,  $\lim_{x\downarrow 0}f(x)\in\mathbb R$ and $f$ has a density which admits a Laplace transform. In general, we have
$\alpha\leq 0$ by definition of $c_*(b)$. This means that all conditions in Theorem \ref{thm_renewal} are satisfied and we can conclude that $U$ is strongly quasi-convex. Now assume $\Pi= 0$. Then $U(x)=\kappa_+ q \int_0^x W^{(q)}(z)\mathrm d z - G_{r_*(b)}(c_*(b)) W^{(q)}(x)$ and
	\begin{equation*}
	\frac{U'(x)}{W^{(q)\prime}(x)} = \kappa_+ q  \frac{W^{(q)}(x)}{W^{(q)\prime}(x)} - G_{r_*(b)}(c_*(b))
	\end{equation*}
	is strictly increasing because $\frac{W^{(q)}(x)}{W^{(q)\prime}(x)}$ is so which is easy to verify from the explicit expression for $W^{(q)}$ when $X$ is a Brownian motion plus drift (see \cite{scalereview}*{p. 102}). Thus there exists $x_0\in[0,\infty]$ such that $U'(x)<0$ for $0<x<x_0$ and $U'(x)>0$ for $x>x_0$, which means that $U$ is strongly quasi-convex on $(0,\infty)$.
	
	(ii). Since $\kappa_+=\kappa_-$, we have $c_*(b)=0$ by Lemma \ref{lem_cstar}\ref{item_cis0?}. We are done if we prove that
	$\frac{\phi''_{0,r}(x)}{W^{(q)\prime}(x+r)}$ is increasing in $x>0$ for any $0<r<x_h$ (recall Lemma \ref{lem_rstar}\ref{item_bound_rstar}). Fix $0<r<x_h$. By \eqref{overshoot_X} with $f(x)=\mathbf 1_{\{x+r\geq 0\}}$,
	for $-r<0\leq x$,
	\begin{equation*}
	\begin{split}
	0
	= & \mathbb E_0 \left[ \mathrm e^{-q\tau_{-r}^-} \mathbf 1_{\{X_{\tau_{-r}^-}+r\geq 0\}} \mathbf 1_{ \{\tau_{-r}^-<\tau_x^+\} } \right] \\
	= & 1 - \frac{W^{(q)}(r) }{ W^{(q)}(x+r)}  + \int_{-r}^x h'(z+r) \left( \frac{W^{(q)}(r) }{ W^{(q)}(x+r)} W^{(q)}(x-z) - W^{(q)}(-z)  \right) \mathrm d z,
	\end{split}
	\end{equation*}
	where the first equality holds since $X$ does not creep as $\sigma=0$. Consequently, via \eqref{repr_phi_derivs},
	\begin{equation*}
	\begin{split}
	\frac1{\kappa_-}\phi'_{0,r}(x) = & 1 -  \int_{0}^{x} h'(z+r) W^{(q)}(x-z)\mathrm d z -   h(r) W^{(q)}(x) \\
	= &   \frac{ W^{(q)}(x+r)}{W^{(q)}(r)}  + \int_{-r}^{0} h'(z+r) \left(  W^{(q)}(x-z) -  \frac{ W^{(q)}(x+r)}{W^{(q)}(r)} W^{(q)}(-z)  \right)\mathrm d z  \\
	& -   h(r) W^{(q)}(x).
	\end{split}
	\end{equation*}
	Note that from the first line in the above equation it is easy to see that $\phi'_{0,r}(x)$ is continuously differentiable for $x>0$.
	Recalling \eqref{taus}, because
\begin{equation*}
	\int_0^\infty \mathrm e^{- q t}\mathbb P_0(X^x_t\in\mathrm d z, t<S_{x,-r})\mathrm d t = \left( \frac{W^{(q)}(r) }{ W^{(q)\prime}(x+r)} W^{(q)\prime}(x-z) - W^{(q)}(-z)  \right) \mathrm d z,
\end{equation*}
see \cite{P}*{Theorem 1(ii)}, we can use Tonelli to deduce,
	\begin{multline*}
	\int_0^x \int_{-r}^{0} h'(z+r) \left(  W^{(q)\prime}(y-z) -  \frac{ W^{(q)\prime}(y+r)}{W^{(q)}(r)} W^{(q)}(-z)  \right)\mathrm d z\mathrm d y \\
	= \int_{-r}^{0} h'(z+r) \left(  W^{(q)}(x-z) -  \frac{ W^{(q)}(x+r)}{W^{(q)}(r)} W^{(q)}(-z)  \right)\mathrm d z.
	\end{multline*}
	Hence for a.e. $x>0$,
	\begin{multline}\label{repr_phiprimeprime_ae}
	\frac{\phi''_{0,r}(x)}{\kappa_-W^{(q)\prime}(x+r)}
	=    \frac{1}{W^{(q)}(r)}  + \int_{-r}^{0} h'(z+r) \left(  \frac{W^{(q)\prime}(x-z)}{W^{(q)\prime}(x+r)}  -  \frac{ W^{(q)}(-z) }{W^{(q)}(r)}  \right)\mathrm d z  \\
	 -   h(r) \frac{W^{(q)\prime}(x)}{W^{(q)\prime}(x+r)}.
	\end{multline}
	As $W^{(q)\prime}$ is log-convex on $(0,\infty)$ (recall Lemma \ref{lem_prop_logconvextail}\ref{item_loeffenrenaud}), $\frac{W^{(q)\prime}(x-z)}{W^{(q)\prime}(x+r)}$ is decreasing in $x>0$ for any $-r\leq z\leq 0$ and $r\geq 0$.  Since $h'(\cdot)<0$ and, as $r<x_h$, $h(r)>0$, it follows that the right hand side of \eqref{repr_phiprimeprime_ae} is an increasing function in $x>0$ and then so is $\frac{\phi''_{0,r}(x)}{W^{(q)\prime}(x+r)}$ since this ratio is continuous in $x$.
\end{proof}

\begin{lemma}\label{lem_rcstar_quasiconc}
	The functions $r_*(\cdot)$ and $c_*(\cdot)$ are quasi-concave on $\mathfrak B$. Consequently, $r_*(\cdot)$ is continuously differentiable on $\mathfrak B$ with the derivative given by
	\begin{equation}\label{repr_rstarprime}
	r_*'(b) 
	= \frac{ \phi''_{c_*(b),r_*(b)}(b) }{  \kappa_- \int_{c_*(b)}^b W^{(q)}(b-\mathrm{d}z)h'(z+r_*(b))  }, \quad b\in\mathfrak B.
	\end{equation}
	If $\kappa_+<\kappa_-$ or $\sigma>0$ or $\int_0^1\theta\Pi(\mathrm d\theta)<\infty$, then  $r_*(\cdot)$ is strictly quasi-concave on $\mathfrak B$ and $c_*(\cdot)$ is strictly quasi-concave on the open, possibly empty interval $\{b\in\mathfrak B: c_*(b)>0\}$.
\end{lemma}
\begin{proof}[\textbf{Proof}]
	Let \[\mathfrak B_1:=\{b\in\mathfrak B: c_*(b)>0\}.\]
By the co-monotonicity property of $c(\cdot)$ and $r(\cdot)$, see Lemma \ref{lem_cstar}\ref{item_comonoton}, there exists $\alpha\geq 0$ such that  $\mathfrak B_1=\{b\in\mathfrak B: r_*(b)>\alpha\}$ and $\mathfrak B\backslash\mathfrak B_1=\{b\in\mathfrak B: r_*(b)\leq \alpha\}$.
	Suppose $r_*(b)$ is not quasi-concave on $\mathfrak B$. Then there exists $b_0,b_1,b_2\in \mathfrak B$ such that $b_1<b_0<b_2$ and $r_*(b_0)<\min\{r_*(b_1),r_*(b_2)\}$.
Since $r_*(b)$ is continuous (recall Lemma \ref{lem_cstar}\ref{item_contdiff_cstar}) we can, without loss of generality, assume $b_0$ is a minimum of $r_*(b)$ on $[b_1,b_2]$. If $r_*(b_0)>\alpha$, then $c_*(\cdot)$ and $r_*(\cdot)$ are differentiable on $(b_1,b_2)$ by Lemma \ref{lem_cstar}\ref{item_contdiff_cstar}. If $r_*(b_0)<\alpha$, then there exists $b_1'<b_2'$ such that $b_0\in(b_1',b_2')\subset(b_1,b_2)$, $r_*(b_0)<\min\{r_*(b_1'),r_*(b_2')\}$ and $c_*(b)=0$ for $b\in(b_1',b_2')$ and so $c_*(\cdot)$ and $r_*(\cdot)$ are differentiable on $(b_1',b_2')$ by Lemma \ref{lem_rstar}\ref{item_diff_rstar} in combination with Lemma \ref{lem_cstar}\ref{item_cis0?}. If $r_*(b_0)=\alpha$ then by continuity of $c_*(\cdot)$ and $r_*(\cdot)$ and by minimality of $r_*(b_0)$, we have $G_{r_*(b)}(c_*(b))=0$ for $b\in(b_1,b_2)$. We can then follow the arguments in the proof of Lemma \ref{lem_cstar}\ref{item_contdiff_cstar} to conclude that $c_*(\cdot)$ and $r_*(\cdot)$ are differentiable on $(b_1,b_2)$. So without loss of generality we can assume that $c_*(\cdot)$ and $r_*(\cdot)$ are  differentiable on $(b_1,b_2)$ and either $G_{r_*(b)}(c_*(b))=0$ for  $b\in(b_1,b_2)$ or $c_*(b)=0$ for $b\in(b_1,b_2)$. Then for $b\in(b_1,b_2)$ we have by Lemma \ref{lem_rstar}\ref{item_diff_rstar} and \eqref{repr_phi_derivs}, since either $G_{r_*(b)}(c_*(b))=0$  or $c_*'(b)=0$,
	\begin{equation}\label{repr_rstarprime_b1b2}
	\begin{split}
	r_*'(b) = & \left( \frac{\partial}{\partial b} r_*(b,c) \right)_{c=c_*(b)} + c_*'(b) \left(  \frac{\partial}{\partial c}r_*(b,c)  \right)_{c=c_*(b)} \\
	= & \frac{ \phi''_{c_*(b),r_*(b)}(b) }{  \kappa_- \int_{c_*(b)}^b W^{(q)}(b-\mathrm{d}z)h'(z+r_*(b))  }.
	\end{split}
	\end{equation}
	We can further assume without loss of generality that $r_*(b)<r_*(b_2)$ for $b\in(b_1,b_0)$ (by redefining $b_1$ as $\sup\{b\in(b_1,b_0):r_*(b)\geq r_*(b_2)\}$ if needed).
	Now let $b_1'\in(b_1,b_0)$ be such that $r_*'(b_1')<0$ which must exists since otherwise $r_*(b_0)\geq r_*(b_1)$. Let $b_2':=\sup\{b\in(b_0,b_2):r_*(b)\leq r_*(b_1')\}.$
Then, since $r_*(b_1')<r_*(b_2)$ and $b_0$ is a minimum of $r_*(b)$ on $[b_1,b_2]$, we must have $r_*(b_2')=r_*(b_1')$ and $r_*'(b_2')\geq 0$. But then by \eqref{repr_rstarprime_b1b2} and Lemma \ref{lem_cstar}\ref{item_comonoton}, $\phi''_{c_*(b_1'),r_*(b_1')}(b_1')>0$ and $\phi''_{c_*(b_1'),r_*(b_1')}(b_2')=\phi''_{c_*(b_2'),r_*(b_2')}(b_2')\leq 0$, which forms a contradiction with Lemma \ref{lem_phiprimequasiconvex} as $b_1'<b_2'$. Hence $r_*(\cdot)$ is quasi-concave on $\mathfrak B$.

Consequently, $\mathfrak B_1=\{b\in\mathfrak B: r_*(b)>\alpha\}$ is an open, possibly empty interval and $c_*(\cdot)$ is quasi-concave on $\mathfrak B$ by Lemma \ref{lem_cstar}\ref{item_comonoton}. If $\mathfrak B_1$ is empty, then $r_*(\cdot)=r_*(\cdot,0)$ is continuously differentiable on $\mathfrak B$ by Lemmas \ref{lem_rstar}\ref{item_diff_rstar} and \ref{lem_cstar}\ref{item_cis0?}. If $\mathfrak B_1=\mathfrak B$, then $r_*(\cdot)$ is continuously differentiable on $\mathfrak B$ by Lemma \ref{lem_cstar}\ref{item_contdiff_cstar}. If $\mathfrak B_1$ and $\mathfrak B\backslash\mathfrak B_1$ are both nonempty, then $\mathfrak B_1$ is of the form $(b_-,b_+)$ for some $b_-,b_+\in\mathfrak B$ with $b_-<b_+$ and we have either $\int_0^1\theta\Pi(\mathrm d\theta)<\infty$ or $\kappa_+=\kappa_-$ by Lemma \ref{lem_cstar}\ref{item_cis0?}. Then $r_*(\cdot)$ is continuously differentiable on $(0,b_-)\cap\mathfrak B$ and $(b_+,\infty)\cap\mathfrak B$ by Lemma \ref{lem_rstar}\ref{item_diff_rstar} since $c_*(\cdot)=0$ on those intervals. Since $r_*(b)$ is continuously differentiable for $b\in\mathfrak B_1$ by Lemma \ref{lem_cstar}\ref{item_contdiff_cstar} with $\left(\frac{\partial}{\partial c}r_*(b,c)  \right)_{c=c_*(b)}=0$, it follows that $\lim_{b\uparrow b_-} r_*'(b)= \left( \frac{\partial}{\partial b} r_*(b,c) \right)_{b=b_-,c=c_*(b_-)}=\lim_{b\downarrow b_-}r_*'(b)$ and the same holds with $b_-$ replaced by $b_+$. Hence $r_*(\cdot)$ is continuously differentiable on $\mathfrak B$ and further \eqref{repr_rstarprime} holds by the same arguments that led to \eqref{repr_rstarprime_b1b2}.
	
	For the last statement, assume  $\kappa_+<\kappa_-$ or $\sigma>0$ or $\int_0^1\theta\Pi(\mathrm d\theta)<\infty$. Assume $r_*(\cdot)$ is not strictly quasi-concave on $\mathfrak B$. Then  by quasi-concavity of $r_*(b)$ there exists $b_1,b_2\in \mathfrak B$ such that $b_1<b_2$ and $r_*(b)=r_*(b_1)$ (and further $c_*(b)=c_*(b_1)$) for all $b\in[b_1,b_2]$. Hence $r_*'(b)=0$ for all $b\in(b_1,b_2)$ and so $\phi''_{c_*(b_1),r_*(b_1)}(b)=\phi''_{c_*(b),r_*(b)}(b)=0$ for all $b\in(b_1,b_2)$ by \eqref{repr_rstarprime}. But this contradicts the strong quasi-convexity of $\phi'_{c_*(b_1),r_*(b_1)}(\cdot)$  on $(c_*(b_1),\infty)$, see Lemma \ref{lem_phiprimequasiconvex}. Thus $r_*(\cdot)$ is strictly quasi-concave on $\mathfrak B$ and consequently, via lemma \ref{lem_cstar}\ref{item_comonoton}, $c_*(\cdot)$ is strictly quasi-concave on $\mathfrak B_1$.
\end{proof}
 As we should maximise $r_*(\cdot)$, we define
\begin{equation}\label{optimalb}
b_*:=\inf\{b\in\mathfrak B:r_*'(b)<0\},
\end{equation}
assuming $\mathfrak B$ is nonempty.
In the next lemma we provide several properties of $b_*$. Note that item \ref{item_b*is0} below is consistent with \cite{GajekKuciniski}*{Remark 11}. As explained in the beginning of Section \ref{sec:optimalbarriers}, the first set of conditions in \cite{GajekKuciniski}*{Remark 11} correspond in our setup to $\mathfrak B=\emptyset$.
\begin{lemma}\label{lem_bstar}
	 The following holds under the assumption $\mathfrak B\neq\emptyset$.
		\begin{enumerate}[label=(\roman*),ref=(\roman*)]
		\item\label{item_b*a*} 	With $\astar$ as in Lemma \ref{lem_prop_logconvextail}\ref{item_loeffenrenaud}, we have $b_*\in[0,\astar)$ unless $\astar=0$ in which case $b_*=0$.
		\item\label{item_b*sigma} If $\sigma>0$, then $b_*\in\mathfrak B$.
		\item\label{item_b*is0} $b_*=0$ if and only if $\sigma=0$, $\Pi(0,\infty)<\infty$ and  $\frac{\overline\Pi(r_*(0,0))+q}{\Pi(0,\infty)+q}\geq (1-1/\kappa_-)$, where $r_*(0,0)$ is defined as the unique $r>0$ such that $h(r)=p(1-1/\kappa_-)$.
		\item\label{item_phi00} If $b_*=0$, then $\phi'_{0,r_*(0,0)}(\cdot)$ is strongly increasing on $(0,\infty)$.
		\end{enumerate}
  \end{lemma}
\begin{proof}[\textbf{Proof}]
	Assume $\int_0^1\theta\Pi(\mathrm d\theta)=\infty$ and $\sigma=0$. We show that then $b_*\in(0,\infty]$. Let $b\in\mathfrak B$. If $\kappa_+<\kappa_-$, then there exists $b'\in(0,b)$ such that $G_{r_*(b)}(z)\leq 0$ for all $z\in(0,b)$ since $\lim_{z\downarrow 0}G_r(z)=-\infty$ when $\kappa_+<\kappa_-$. Hence $\int_{c_*(b')}^{b'}W^{(q)}(b'-\mathrm d z)G_{r_*(b)}(z) \leq 0<\kappa_+-1$ and thus, by \eqref{def_rstar}, $r_*(b')<r_*(b)$ since $G_r(\cdot)$ is decreasing in $r$ for each $z>0$. Similarly, if $\kappa_+=\kappa_-$, then $c_*(b')=0$ for all $b'>0$ (recall Lemma \ref{lem_cstar}\ref{item_cis0?}) and $\int_{c_*(b')}^{b'}W^{(q)}(b'-\mathrm d z)G_{r_*(b)}(z) = \kappa_-\int_0^{b'} W^{(q)}(b'-\mathrm d z)h(z+r_*(b))\leq \kappa_- h(r_*(b))W^{(q)}(b')<\kappa_+-1$ for $b'>0$ sufficiently small since $W^{(q)}(0)=0$, which implies $r_*(b')<r_*(b)$ for $b'>0$ sufficiently small. So if $\int_0^1\theta\Pi(\mathrm d\theta)=\infty$ and $\sigma=0$, then $r_*(\cdot)$ cannot be decreasing on $(0,\infty)$ and thus $b_*\in(0,\infty]$.
	
	Now assume $\sigma>0$. We show that $b_*\in\mathfrak B\cup\{\infty\}$ (then \ref{item_b*sigma} will follow once we show \ref{item_b*a*}). Let $b\in\mathfrak B$. Suppose first that for all $\epsilon>0$ there exists $b'\in\mathfrak B\cap(0,b)$ such that $b'-c_*(b')<\epsilon$. Then for any $\epsilon>0$ with $b'\in\mathfrak B\cap(0,b)$ such that $b'-c_*(b')<\epsilon$, since $W^{(q)}$ is increasing and $h(\cdot)$ decreasing,
\begin{equation*}
	\begin{split}
		\int_{c_*(b')}^{b'} W^{(q)}(b'-\mathrm d z) G_{r_*(b)}(z) \leq & \kappa_- \int_{c_*(b')}^{b'} W^{(q)}(b'-\mathrm d z) h(z+r_*(b)) \\
		\leq & \kappa_- h(r_*(b)) W^{(q)}(b'-c_*(b')) \\\
		\leq & \kappa_- h(r_*(b)) W^{(q)}(\epsilon).
	\end{split}
\end{equation*}
So by picking $\epsilon>0$ such that $\kappa_- h(r_*(b)) W^{(q)}(\epsilon)<\kappa_+-1$, which is possible since $W^{(q)}(0)=0$, we see that there exists $b'\in\mathfrak B\cap(0,b)$ such that $r_*(b')<r_*(b)$ by \eqref{def_rstar} and $G_r(\cdot)$ being decreasing in $r$. On the other hand, suppose there exists $\epsilon>0$ such that for all $b'\in\mathfrak B\cap(0,b)$, $b'-c_*(b')\geq\epsilon$. Then for any $b'\in\mathfrak B\cap(0,b)$, by using \eqref{integ_eqs} and since $c_*(b')<x_h$ by Lemma \ref{lem_cstar}\ref{item_bound_rc} and $h(z+r)-h(z)\leq -qr$ for any $r,z>0$,
\begin{equation*}
	\begin{split}
		\int_{c_*(b')}^{b'} W^{(q)}(b'-\mathrm d z) G_{r_*(b)}(z) = &  \int_{c_*(b')}^{b'} W^{(q)}(b'-\mathrm d z) G_{0}(z) \\
		&  + \kappa_- \int_{c_*(b')}^{b'} W^{(q)}(b'-\mathrm d z) [h(z+r_*(b))-h(z)] \\
		\leq & \kappa_+\int_{0}^{b'} W^{(q)}(b'-\mathrm d z) h(z) - \kappa_- q r_*(b) W^{(q)}(b'-c_*(b'))  \\
		\leq & \kappa_+ - \kappa_+\frac{\sigma^2}2 W^{(q)\prime}(b') - \kappa_- q r_*(b) W^{(q)}(\epsilon).
	\end{split}
\end{equation*}
Now choosing $b'\in\mathfrak B\cap(0,b)$ such that $\kappa_+\frac{\sigma^2}2 W^{(q)\prime}(b')> 1- \kappa_- q r_*(b) W^{(q)}(\epsilon)$ which is possible by picking $b'$ close to the left endpoint of $\mathfrak B$ which is strictly positive, we see that $r_*(b')<r_*(b)$ for some $b'\in\mathfrak B\cap(0,b)$. So if $\sigma>0$, then $r_*(\cdot)$ cannot be decreasing on $\mathfrak B$ and thus $b_*\in\mathfrak B\cup\{\infty\}$.
	
	Assume $\int_0^1\theta\Pi(\mathrm d\theta)<\infty$ and $\sigma=0$. Define, consistently with \eqref{def_rstar} and item \ref{item_b*is0}, $r_*(0,0)=\inf\{r>0: h(r)  \leq p(1 -1/\kappa_-) \}$. We have $r_*(0,0)>0$ by \eqref{h_specialcase} as $p>0$ and, by following the arguments of the proof of Lemma \ref{lem_rstar}\ref{item_diff_rstar}, $(b,c)\mapsto r_*(b,c)$ is continuous for $b\in [0,\infty)$ and $c\in[0,\bar c(b)]$ where we set $\bar c(0):=0$. Let $G_r(0):=\lim_{x\downarrow 0}G_r(x)$ for $r>0$.
Since 
$
G_{r_*(0,0)}(0) = \kappa_- h(r_*(0,0))+(\kappa_+-\kappa_-)h(0) = p(\kappa_+-1)> 0,
$
it follows by continuity that there exists $\epsilon>0$ such that for all $b\in(0,\epsilon)$, $G_{r_*(b,0)}(0)>0$ and thus $c_*(b)=0$. Hence for $b\in(0,\epsilon)$, by using \eqref{integ_eqs},
\begin{equation*}
	\begin{split}
		\int_{c_*(b)}^b W^{(q)}(b-\mathrm d z)G_{r_*(0,0)}(z) = & \int_{0}^b W^{(q)}(b-\mathrm d z)G_{r_*(0,0)}(z) \\
		= & \kappa_- \int_{0}^b W^{(q)}(b-\mathrm d z)h(z+r_*(0,0)) + \kappa_+-\kappa_- \\
		= & \kappa_- \left( \int_{0}^b W^{(q)}(b-\mathrm d z)h(z+r_*(0,0)) -(1-1/\kappa_-) \right) \\
		& + \kappa_+-1.
	\end{split}
\end{equation*}
Let $U(b)= \int_{0}^b W^{(q)}(b-\mathrm d z)h(z+r_*(0,0))$, $b\geq 0$. Then $U(0)=W^{(q)}(0)h(r_*(0,0))=(1-1/\kappa_-)$ and using \eqref{integeq_Wqprime} and \cite{chazaletal}*{Lemma 2.4}, 
\begin{equation*}
	\begin{split}
		U'(b) =  & \int_{0}^b h'(b+r_*(0,0)-z) W^{(q)}(\mathrm d z) + h(r_*(0,0)) W^{(q)\prime}(b) \\
		= & \int_{0}^b \left( h'(b+r_*(0,0)-z) + \frac{h(r_*(0,0))}p [\overline\Pi(b-z)+q] \right) W^{(q)}(\mathrm d z)  \\
		= & -\int_{0}^b \left( [\overline\Pi(b+r_*(0,0)-z)+q] - (1-1/\kappa_-)  [\overline\Pi(b-z)+q] \right) W^{(q)}(\mathrm d z).
	\end{split}
\end{equation*}
With $f(x):= [\overline\Pi(x+r_*(0,0))+q] - (1-1/\kappa_-) [\overline\Pi(x)+q]$, we see that $\frac{f(x)}{\overline\Pi(x)+q}$ is strictly increasing for $x>0$ by Lemma \ref{lem_prop_logconvextail}\ref{item_ratiolevymeas}. Hence, with $f(0):=\lim_{x\downarrow 0}f(x)$, if $f(0)< 0$, which is equivalent to $\frac{\overline\Pi(r_*(0,0))+q}{\Pi(0,\infty)+q}< (1-1/\kappa_-)$, then $U'(b)>0$ for $b\in(0,\epsilon')$ for some $\epsilon'\in(0,\epsilon)$ which means that, for $b\in(0,\epsilon')$,
\begin{equation*}
\begin{split}
\int_{c_*(b)}^b W^{(q)}(b-\mathrm d z)G_{r_*(0,0)}(z) = & \kappa_- \left( U(b)-(1-1/\kappa_-) \right) + \kappa_+ -1 \\
> & \kappa_- \left( \lim_{x\downarrow 0}U(x)-(1-1/\kappa_-) \right) + \kappa_+ -1 \\
= & \kappa_+-1.
\end{split}
\end{equation*}
Hence if $f(0)<0$, then $r_*(b)>r_*(0,0)$ for $b\in(0,\epsilon)$ by \eqref{def_rstar} and thus $b_*\in(0,\infty]$. On the other hand, if $f(0)\geq 0$, which is equivalent to $\frac{\overline\Pi(r_*(0,0))+q}{\Pi(0,\infty)+q}\geq (1-1/\kappa_-)$ (and implies $\Pi(0,\infty)<\infty$), then $U'(b)<0$ for all $b>0$ and so $r_*(b)<r_*(0,0)$ for all $b\in(0,\epsilon)$ which implies $b_*=0$. Since $\phi'_{0,r_*(0,0)}(b)=\kappa_+-\int_{0}^b W^{(q)}(b-\mathrm d z)G_{r_*(0,0)}(z)$  for $b>0$ by \eqref{notation_simplif}, it follows that $\phi''_{0,r_*(0,0)}(b)=-\kappa_- U'(b)>0$ for all $b>0$ if $b_*=0$. We have now proven items \ref{item_b*is0} and \ref{item_phi00}.
	
It remains to show \ref{item_b*a*}.  To do so we extend the function $G_r(z)$ by setting $G_r(z)=\kappa_-h(z+r)$ for $z\in(-r,0)$ and $r>0$.
	Then for $r>0$ and $0\leq c\leq x$,  by \eqref{notation_simplif} and \eqref{integ_eqs},
	\begin{equation*}
	\begin{split}
	\phi_{c,r}(x) = & f_{r}(x) - \int_c^x W^{(q)}(x-z)G_{r}(z)\mathrm d z \\
	= & f_{r}(x) - (\kappa_+-\kappa_-)\int_0^x W^{(q)}(x-z)h(z)\mathrm d z + \kappa_-\int_{-r}^x W^{(q)}(x-z) h(z+r)\mathrm d z \\
	&  + \int_{-r}^c W^{(q)}(x-z) G_{r}(z)\mathrm d z\\
	= & \int_{-r}^c W^{(q)}(x-z) G_{r}(z)\mathrm d z  + \frac{\sigma^2}2   (\kappa_+-\kappa_-)W^{(q)}(x)  + \frac{\sigma^2}2\kappa_- W^{(q)}(x+r).
	\end{split}
	\end{equation*}
Assume first $\astar\in\mathfrak B$. Then $\astar>0$ and by the last equation,
	\begin{multline*}
	\phi''_{c_*(\astar),r_*(\astar)}(\astar) = \int_{-r_*(\astar)}^{c_*(\astar)} W^{(q)\prime\prime}(\astar-z) G_{r_*(\astar)}(z)\mathrm d z  \\ + \frac{\sigma^2}2   (\kappa_+-\kappa_-)W^{(q)\prime\prime}(\astar)  + \frac{\sigma^2}2\kappa_- W^{(q)\prime\prime}(\astar+r_*(\astar)),
	\end{multline*}
	where $W^{(q)\prime\prime}(x)$ denotes the left-derivative of $W^{(q)\prime}(x)$ which exists since $W^{(q)\prime}(x)$ is (log-)convex. By Lemma \ref{lem_prop_logconvextail}\ref{item_loeffenrenaud}, we have
$W^{(q)\prime\prime}(\astar-z)>0$ for $z\in(-r_*(\astar),0)$ and $W^{(q)\prime\prime}(\astar-z)\leq 0$ for $z\in(0,c_*(\astar))$. Further, if $\sigma>0$, then $W^{(q)\prime}(\cdot)$ is continuously differentiable on $(0,\infty)$ and so $W^{(q)\prime\prime}(\astar)=0$. Combining this with  $G_{r_*(\astar)}(z)=\kappa_- h(z+r_*(\astar))\geq 0$ for $z\in(-r_*(\astar),0)$ (see Lemma \ref{lem_cstar}\ref{item_bound_rc}) and $G_{r_*(\astar)}(z)\leq 0$ for $z\in(0,c_*(\astar))$ (see \eqref{def_cstar}), we see that $\phi''_{c_*(\astar),r_*(\astar)}(\astar)>0$.
Therefore $r_*'(\astar)<0$ by \eqref{repr_rstarprime} and so by continuity of $r_*'(\cdot)$ on $\mathfrak B$ (recall Lemma \ref{lem_rcstar_quasiconc}), we can conclude that $b_*<\astar$. Assume now instead $\astar\notin\mathfrak B$. As we assumed $\mathfrak B\neq\emptyset$ and $\astar$ is a minimiser of $W^{(q)\prime}(\cdot)$ on $[0,\infty)$, we have by \eqref{derivscale_at0}, $\sigma=0$,  $\Pi(0,\infty)<\infty$ and thus $\astar=0$. Consequently, $W^{(q)\prime}(x)\geq W^{(q)\prime}(0)$ 
 for all $x>0$ by Lemma \ref{lem_prop_logconvextail}\ref{item_loeffenrenaud}  and therefore, via \eqref{integeq_Wqprime} and \eqref{derivscale_at0}, writing $r=r_*(0,0)$ for simplicity,
	\begin{equation*}
	\begin{split}
	W^{(q)\prime}(r) = &    \int_0^r \frac{\overline\Pi(r-y)+q}p W^{(q)\prime}(y)\mathrm d y + \frac{\overline\Pi(r)+q}p W^{(q)}(0) \\
	\leq  &  \frac{W^{(q)\prime}(r)}p\int_0^r (\overline\Pi(y)+q)\mathrm d y + \frac{\overline\Pi(r)+q}{p^2}.
	\end{split}
	\end{equation*}
	Since $\int_0^r (\overline\Pi(y)+q)\mathrm d y=p-h(r)=p/\kappa_-$ (see \eqref{h_specialcase}), this inequality and \eqref{derivscale_at0} yields,
	\begin{equation*}
	\begin{split}
	\frac{\overline\Pi(r)+q}{p^2} \geq & (1-1/\kappa_-)  (W^{(q)\prime}(r) -W^{(q)\prime}(0) ) + (1-1/\kappa_-)\frac{\Pi(0,\infty)+q}{p^2} \\
	 \geq & (1-1/\kappa_-)\frac{\Pi(0,\infty)+q}{p^2}.
	\end{split}
	\end{equation*}
	This implies $b_*=0$ by item \ref{item_b*is0}. Item \ref{item_b*a*}, and therefore item \ref{item_b*sigma}, is now proven as well.
\end{proof}

\section{The optimal control problem and its solution}\label{sec:optimal}

We start this section by defining rigorously our optimal control problem, which was informally described in Section \ref{sec:intro}.
Given the spectrally negative L\'evy process $X$ with L\'evy triplet $(\gamma,\sigma,\Pi)$ and given $x\in\mathbb R$, we denote by $\mathcal F^x=\{\mathcal F_t^x:t\geq 0\}$ the natural filtration of $X$ completed with respect to $\mathbb P_x$. We further fix $q>0$ (the discount rate) and $1<\kappa_+\leq\kappa_-$ (the multiplicative cost parameters).

\begin{definition}\label{def_adm_control}
	A pair $\xi=(D^\xi,C^\xi)=\{(D^\xi_t,C^\xi_t):t\geq 0\}$ of stochastic processes is called an admissible control under $\mathbb P_x$ if  
\begin{enumerate*}[label=(\roman*),ref=(\roman*)]
\item\label{item_admis_adapt}  $D^\xi$ and $C^\xi$ are increasing, left-continuous $\mathcal F^x$-adapted processes starting at zero,
\item\label{item_admis_lumpsum} $\lim_{s\downarrow t}D_{s}^\xi-D_t^\xi\leq U_t^\xi\vee 0$ for all $t\geq 0$ where $U_t^\xi :=X_t-D_t^\xi+C_t^\xi$ and
\item\label{item_admis_expcap} $\mathbb E_{x} \left[ \int_0^{\infty} \mathrm e^{-q t} \mathrm d C^\xi_t \right] < \infty$.
\end{enumerate*}
We write $\Xi_x$ for the set of all admissible controls under $\mathbb P_{x}$.	
\end{definition}

Note that  $D^\xi$ and $C^\xi$ represent respectively the cumulative dividends and capital injections over time under $\xi$ and that conditions \ref{item_admis_lumpsum} and \ref{item_admis_expcap} are standard within the literature on optimal dividend and capital injections problems.
For $\xi\in\Xi_x$ the corresponding ruin/bankruptcy time is defined as
$
T^\xi = \inf \left\{ t\geq 0: \lim_{s\downarrow t} U_s^\xi < 0 \right\} 
$
and its shareholder value is defined as
\begin{equation*}
	v_\xi(x)=\mathbb{E}_x\left[ \int_{0}^{T^\xi} \mathrm{e}^{-qt}  \mathrm{d} \left( D_t^\xi - \kappa_+ C_t^{\xi,+} - \kappa_- C^{\xi,-}_t \right) \right],
\end{equation*}
where $C_t^{\xi,-}=-\sum_{0\leq s< t} (U_s^\xi\wedge 0)\mathbf 1_{\{s<T^\xi\}}$ and $C_t^{\xi,+}=C_t^\xi-C_t^{\xi,-}$.
The optimal control problem consists of finding the (optimal) value function $v_*$ 
defined by
\begin{equation*}
	v_*(x)=\sup_{\xi\in\Xi_x}v_\xi(x)
\end{equation*}
and, for each $x\in\mathbb R$, an optimal strategy $\xi_*\in\Xi_x$ such that $v_{\xi_*}(x)=v_*(x)$.

\bigskip

Next we give a verification lemma for our optimal control problem. The proof of our verification lemma is simpler than the one used in \cite{GajekKuciniski}*{Proof of Theorem 14} where the UBV case with $\sigma=0$ is excluded. In particular we do not need to work with local times due to invoking the trick mentioned in \cite{noba}*{Remark 5.9}. Recall that $\mathcal A_q$ and $\mathcal D_{\mathcal A}$ were defined in Section \ref{sec:prel}, see in particular \eqref{genfuncgen}.
\begin{lemma}\label{lem_verif}
Suppose that  $v:\mathbb R\to\mathbb R$ is continuous on $\mathbb R$, lies in $\mathcal D_{\mathcal A}$ and in the UBV case assume further that, for any given $\epsilon>0$, $v''$ is bounded on $[\epsilon,\infty)$.  Suppose in addition that
\begin{align}
\mathcal A_q v(x)\leq 0, & \quad x>0, \label{verif_HJB} \\
v(x)\geq 0, & \quad x\in\mathbb R, \label{verif_pos}\\
1\leq v'(x)\leq \kappa_+, & \quad x>0, \label{verif_deriv} \\
v(x+y) - v(x) \leq \kappa_- y, & \quad x<0,y\in[0,-x] \label{verif_below0}.	
\end{align}
	Then $v(x)\geq v_*(x)$ for all $x\in\mathbb R$.
\end{lemma}
\begin{proof}[\textbf{Proof}]
 We fix $\epsilon>0$ and write
\[w(x):=
v(x+\epsilon), \quad x\in\mathbb R.\]
We now arbitrarily fix $x\in\mathbb R$ and an admissible strategy $\xi\in\Xi_x$ and show that $w(x)\geq v_\xi(x)$. Once established this finishes the proof as then continuity of $v$ implies $v(x)\geq v_\xi(x)$. 
	To this end, let $D^\xi, C^\xi, C^{\xi,-}, C^{\xi,+}, U^\xi$
be as defined earlier in this section and let $\widetilde{D}^\xi, \widetilde{C}^\xi, \widetilde{C}^{\xi,-}, \widetilde{C}^{\xi,+}, \widetilde{U}^\xi$  be their right-continuous modifications.
Note that, because the filtration $\mathcal F^x$ satisfies the usual conditions (and so is in particular right-continuous),  these right-continuous modifications are all $\mathcal F^x$-adapted processes. Note further that $T^\xi=\inf\{t>0:\widetilde U_t^\xi <0\}$.
	Since $\widetilde{U}^\xi$ is a semi-martingale, $\epsilon>0$, $\widetilde U_t^\xi\geq 0$ for $t\in[0,T^\xi)$ and due to the smoothness assumptions on $v$, we can use 
	the change of variables formula (see \cite{protter}*{Theorem II.31} in the BV case or It\^o's formula (see \cite{protter}*{Theorem II.32}) in the UBV case
    on $\mathrm{e}^{-q(t\wedge T^\xi)}w(\widetilde{U}^\xi_{t\wedge T^\xi})$ to deduce
	\begin{equation}
	\label{impulse_verif_1}
	\begin{split}
	\mathrm{e}^{-q(t\wedge T^\xi)}w(\widetilde{U}^\xi_{t\wedge T^\xi})-w(\widetilde{U}^\xi_0)
	= & \int_{0+}^{t\wedge T^\xi}\mathrm{e}^{-qs}  \mathrm d w(\widetilde{U}^\xi_{s})	- \int_{0+}^{t\wedge T^\xi}\mathrm{e}^{-qs}  q w(\widetilde{U}^\xi_{s-})  \mathrm{d}s\\
	= & \int_{0+}^{t\wedge T^\xi}\mathrm{e}^{-qs} \left( \frac{\sigma^2}{2} w''(\widetilde{U}^\xi_{s-})-q w(\widetilde{U}^\xi_{s-}) \right) \mathrm{d}s  \\
	& +\int_{0+}^{t\wedge T^\xi}\mathrm{e}^{-qs}w'(\widetilde{U}^\xi_{s-}) \mathrm{d}  ( X_s - (\widetilde{D}^\xi)^c_s +  (\widetilde{C}^\xi)^c_s  )  \\
	& + \sum_{0<s\leq t\wedge T^\xi}\mathrm{e}^{-qs}[\Delta w(\widetilde{U}^\xi_s)-w'(\widetilde{U}^\xi_{s-})  \Delta X_s ],
	\end{split}
	\end{equation}
	where
	we use the following notation: $Z_{s-}:=\lim_{u\uparrow s}Z_u$, $\Delta w(\widetilde{U}^\xi_s):=w(\widetilde{U}^\xi_s)-w(\widetilde{U}^\xi_{s-})$ and $\Delta Z_s:=Z_s-Z_{s-}$, $Z_s^c:=Z_s-\sum_{0<u\leq s}\Delta Z_u$ for a stochastic process $Z$ with c\`adl\`ag sample paths.
	Moreover, we used the fact that $[\widetilde U^\xi]_s^c =[X-\widetilde D^\xi + \widetilde C^\xi]_s^c
=[X]^c_s=\sigma^2 s$ by the L\'evy-It\^o decomposition of $X$, where $[Z]$ denotes the quadratic variation process of a process $Z$.
	%
  We have,
	\begin{equation}\label{verif_proof_ineq}
	\begin{split}
	\Delta w & (\widetilde{U}^\xi_s) \\
	=  & w(\widetilde U^\xi_{s-} + \Delta X_s - \Delta \widetilde D^\xi_s + \Delta \widetilde C^\xi_s ) -  w(\widetilde U^\xi_{s-}) \\
	= & w(\widetilde U^\xi_{s-} + \Delta X_s) -  w(\widetilde U^\xi_{s-}) \\
	& + w(\widetilde U^\xi_{s-} + \Delta X_s -\Delta \widetilde D^\xi_s ) - w(\widetilde U^\xi_{s-} + \Delta X_s) \\
	& + w(\widetilde U^\xi_{s-} + \Delta X_s -\Delta \widetilde D^\xi_s + \Delta \widetilde C^{\xi,-}_s ) - w(\widetilde U^\xi_{s-} + \Delta X_s -\Delta \widetilde D^\xi_s ) \\	
	& + w(\widetilde U^\xi_{s-} + \Delta X_s -\Delta \widetilde D^\xi_s +  \Delta \widetilde C^{\xi,-}_s + \Delta \widetilde C^{\xi,+}_s ) - w(\widetilde U^\xi_{s-} + \Delta X_s -\Delta \widetilde D^\xi_s + \Delta \widetilde C^{\xi,-}_s ) \\
	\leq & w(\widetilde U^\xi_{s-} + \Delta X_s) -  w(\widetilde U^\xi_{s-}) - \Delta \widetilde D^\xi_s + \kappa_- \Delta \widetilde C^{\xi,-}_s + \kappa_+ \Delta \widetilde C^{\xi,+}_s,
	\end{split}
	\end{equation}
	where for the inequality we used the assumptions \eqref{verif_deriv}-\eqref{verif_below0}, $\epsilon>0$, the continuity of $v$ at $0$, $\kappa_+\leq \kappa_-$ and the facts (i) $\widetilde U^\xi_{s-} + \Delta X_s -\Delta \widetilde D^\xi_s\geq 0$ if $\Delta \widetilde D^\xi_s>0$, see Definition \ref{def_adm_control}\ref{item_admis_lumpsum}, 
	and (ii) $\widetilde U^\xi_{s-} + \Delta X_s -\Delta \widetilde D^\xi_s +  \Delta \widetilde C^{\xi,-}_s \geq 0$ if $\Delta \widetilde C^{\xi,+}_s >0$.
	%
	Now, upon noting that $(\widetilde C^{\xi,-})_s^c=0$ and so $(\widetilde C^\xi)_s^c=(\widetilde C^{\xi,+})_s^c$, we have
	\begin{equation*}
	\begin{split}
	\mathrm{e}^{-q(t\wedge T^\xi)} & w(\widetilde{U}^\xi_{t\wedge T^\xi}) \\
	\leq &  w(\widetilde{U}^\xi_0) + \int_{0+}^{t\wedge T^\xi}\mathrm{e}^{-qs}   \mathcal A_q w(\widetilde{U}^\xi_{s-})   \mathrm{d}s
  -\int_{0+}^{t\wedge T^\xi}\mathrm{e}^{-qs}w'(\widetilde{U}^\xi_{s-})  \mathrm{d} \left( (\widetilde{D}^\xi)_s^c - (\widetilde C^{\xi,+})_s^c \right)   \\
	&  - \sum_{0<s\leq t\wedge T^\xi}\mathrm{e}^{-qs} \left( \Delta \widetilde{D}^\xi_s - \kappa_- \Delta \widetilde C^{\xi,-}_s - \kappa_+ \Delta \widetilde C^{\xi,+}_s \right) \\
	&  + \Bigg\{ \int_{0+}^{t\wedge T^\xi}\mathrm{e}^{-qs}w'(\widetilde{U}^\xi_{s-})\mathrm{d}  [ X_s-\gamma s-\sum_{0<u\leq s}\Delta X_u\mathbf{1}_{\{ |\Delta X_u| > 1\}} ]   \Bigg\} \\
	&  + \Bigg\{ \sum_{0<s\leq t\wedge T^\xi}\mathrm{e}^{-qs}[ w(\widetilde{U}^\xi_{s-}+\Delta X_s)- w(\widetilde{U}^\xi_{s-}) -w'(\widetilde{U}^\xi_{s-})\Delta X_s\mathbf{1}_{\{ |\Delta X_s| \leq 1\}} ]\\
	&  -   \int_{0+}^{t\wedge T^\xi}\int_{0+}^{\infty}\mathrm{e}^{-qs}\left[w(\widetilde{U}^\xi_{s-}-y)-w(\widetilde{U}^\xi_{s-})+w'(\widetilde{U}^\xi_{s-})y\mathbf{1}_{\{0<y\leq 1\}}\right]\Pi(\mathrm{d}y)\mathrm{d}s \Bigg\}.
	\end{split}
	\end{equation*}
	By the L\'evy-It\^o decomposition of $X$ in combination with \eqref{verif_deriv} the expression between the first pair of curly brackets is a local martingale and by the compensation formula (cf. \cite{Kbook}*{Corollary 4.6}) in combination with \eqref{verif_deriv} in the BV case and the bounded second derivative assumption in the UBV case the expression between the second pair of curly brackets is also a local martingale. Let $(T_n)_{n\geq 1}$ be a localising sequence for both local martingales. By using the assumption \eqref{verif_HJB}, we deduce,
	\begin{equation*}
	\begin{split}
	w(\widetilde{U}^\xi_0)
	\geq & \int_{0+}^{t\wedge T^\xi\wedge T_n}\mathrm{e}^{-qs}w'(\widetilde{U}^\xi_{s-})  \mathrm{d}  (\widetilde{D}^\xi_s)^c
	- \int_{0+}^{t\wedge T^\xi\wedge T_n}\mathrm{e}^{-qs}w'(\widetilde{U}^\xi_{s-})  \mathrm{d}(\widetilde C^{\xi,+}_s)^c \\
	& + \sum_{0<s\leq t\wedge T^\xi\wedge T_n}\mathrm{e}^{-qs} \left( \Delta \widetilde{D}^\xi_s - \kappa_- \Delta \widetilde C^{\xi,-}_s - \kappa_+ \Delta \widetilde C^{\xi,+}_s \right) \\
	& + \mathrm{e}^{-q(t\wedge T^\xi\wedge T_n)}w(\widetilde{U}^\xi_{t\wedge T^\xi\wedge T_n}) + M_t \\
	\geq &	\int_{0+}^{t\wedge T^\xi\wedge T_n}\mathrm{e}^{-q s}\mathrm{d} \left( \widetilde{D}^\xi_s -\kappa_+ \widetilde C^{\xi,+}_s - \kappa_- \widetilde C^{\xi,-}_s \right)  + M_t ,
	\end{split}
	\end{equation*}
	where $\{M_t:t\geq0\}$ is a zero-mean martingale and for the last inequality we used assumptions \eqref{verif_pos}-\eqref{verif_deriv} and $(\widetilde C^{\xi,-}_s)^c=0$ .
	By taking expectations under $\mathbb P_x$ and then
	letting $t$ and $n$ go to infinity and using the monotone convergence theorem in combination with the admissibility condition Definition \ref{def_adm_control}\ref{item_admis_expcap},
	\begin{equation*}
	\mathbb E_x[w(\widetilde{U}^\xi_0)] \geq \mathbb{E}_x \left[ \int_{0+}^{T^\xi}\mathrm{e}^{-q s}\mathrm{d} \left( \widetilde{D}^\xi_s -\kappa_+ \widetilde C^{\xi,+}_s - \kappa_- \widetilde C^{\xi,-}_s \right) \right]. 
	\end{equation*}
	Under $\mathbb P_x$,
	\begin{equation*}
	w(\widetilde{U}^\xi_0)= \ w(x-D^\xi_{0+}+ C^{\xi,+}_{0+}+C^{\xi,-}_{0+}) \leq w(x) -D^\xi_{0+}+ \kappa_+ C^{\xi,+}_{0+} + \kappa_- C^{\xi,-}_{0+},
	\end{equation*}
where the inequality follows by the same arguments as used for \eqref{verif_proof_ineq}. Since,
	\begin{equation*}
	\begin{split}
	\mathbb{E}_x \left[ \int_{0+}^{T^\xi}\mathrm{e}^{-q s}\mathrm{d} \left( \widetilde{D}^\xi_s -\kappa_+ \widetilde C^{\xi,+}_s - \kappa_- \widetilde C^{\xi,-}_s \right) \right] = & v_\xi(x) + \mathbb E_x \left[ -D^\xi_{0+} + \kappa_+ C^{\xi,+}_{0+} + \kappa_- C^{\xi,-}_{0+}\right],
	\end{split}
	\end{equation*}
	we deduce $w(x)\geq v_\xi(x)$, which completes the proof.
\end{proof}

Next, we turn our attention to the solution of the optimal control problem under the assumption that $\overline\Pi$ is log-convex. 
Recall the definition of the set $\mathfrak B$ in \eqref{def_mathfrakB}. If $\mathfrak B\neq\emptyset$, which is equivalent to  $\frac12\sigma^2\kappa_+ W^{(q)\prime}(\astar)< 1$ with $\astar$ as in Lemma \ref{lem_prop_logconvextail}\ref{item_loeffenrenaud}, then we define $b_*$ as in \eqref{optimalb} and define $c_*$ and $r_*$ as follows:
\begin{itemize}[itemsep=0em]
	\item if $b_*>0$, $c_*=c_*(b_*)$ and $r_*=r(b_*)=r(b_*,c_*)$ with $r_*(\cdot,\cdot)$ as in \eqref{def_rstar} and $c_*(\cdot)$, $r_*(\cdot)$ as in \eqref{def_cstar},
	\item if $b_*=0$, $c_*=0$ and $r_*=r_*(0,0)$ with $r_*(0,0)$ as in Lemma \ref{lem_bstar}\ref{item_b*is0}.
\end{itemize}   
By the pure dividend strategy at level $a\geq 0$, we mean the strategy where the control is given by $(D^a,C^a)=\{(D^a_t,C^a_t):t\geq 0\}$ where $D^a_t = X_t^a-X_t$, $t>0$ (with $X_t^a$ as in \eqref{refl_process}), $D_0^a=0$ and $C^a_t=0$ for $t\geq 0$. Note that both the pure dividend strategy at level $a\geq 0$ as well as the $(b,c,r)$-strategy as defined in Section \ref{sec:value} are admissible under $\mathbb P_x$ for any $x\in\mathbb R$.
The main result of the paper is the following theorem. 

\begin{theorem}\label{thm_main_detailed}
Assume  $\overline\Pi(\cdot)$ is log-convex. Then the following holds.
	\begin{enumerate}[label=(\roman*),ref=(\roman*)]
		\item Assume $\frac12\sigma^2\kappa_+ W^{(q)\prime}(\astar)< 1$. Then the $(b_*,c_*,r_*)$-strategy is optimal and the value function is given,	with $\phi_{c,r}(\cdot)$ as in \eqref{notation_simplif}, by
		\begin{equation}\label{optim_value_case1}
			v_*(x) = \begin{cases} \phi_{c_*,r_*}(x) & \text{if $x\leq b_*$} \\ x-b_*+\phi_{c_*,r_*}(b_*) & \text{if $x>b_*$} \end{cases}.
		\end{equation}

		\item  Assume $\frac12\sigma^2\kappa_+ W^{(q)\prime}(\astar)\geq 1$. Then the pure dividend barrier strategy at level $\astar$ is optimal and the value function is given by
		\begin{equation}\label{optim_value_case2}
			v_*(x) = \begin{cases} \frac{W^{(q)}(x)}{W^{(q)\prime}(\astar)} & \text{if $x\leq \astar$} \\ x-\astar+ \frac{W^{(q)}(\astar)}{W^{(q)\prime}(\astar)} & \text{if $x>\astar$} \end{cases}.
		\end{equation}
	\end{enumerate}			
\end{theorem}
\begin{proof}[\textbf{Proof}]
Let $\xi$ be the $(b_*,c_*,r_*)$-strategy if $\frac12\sigma^2\kappa_+ W^{(q)\prime}(\astar)< 1$ (case (i)) and the pure dividend barrier strategy at level $\astar$ if  $\frac12\sigma^2\kappa_+ W^{(q)\prime}(\astar)\geq 1$ (case (ii)).
By  Lemma \ref{lem_bstar}\ref{item_b*sigma}-\ref{item_b*is0} and  Lemma \ref{lem_cstar}\ref{item_cstar_bound}, $r_*>0$ in case (i). Hence by Lemma \ref{lem_rstar}\ref{item_rstarpos} and Theorem \ref{lem_valuefunction}, $v_{\xi}(x)$, the shareholder value of $\xi$, is given by the right hand side of \eqref{optim_value_case1} in case (i). In case (ii), $v_{\xi}(x)$ is given by the right hand side of \eqref{optim_value_case2}, see \eqref{value_barrierstrat}. We are done if we show that $v_{\xi}$ satisfies the conditions of the verification lemma (Lemma \ref{lem_verif}).

Assume we are in  case (ii). As $\sigma>0$ in that case, $W^{(q)}$ is twice continuously differentiable on $(0,\infty)$ and thus, as $\astar$ is a minimiser of $W^{(q)\prime}$ on $[0,\infty)$, $v_{\xi}$ is twice continuously differentiable on $(0,\infty)$.
Clearly,  $v_{\xi}''$ is bounded on $[\epsilon,\infty)$ for $\epsilon>0$. Further, as $\sigma>0$, we have $W^{(q)}(0)=0$ and thus $v_{\xi}$ is continuous on $\mathbb R$. Moreover, \eqref{verif_HJB} holds and $v_{\xi}'(x)\geq 1$ for $x>0$  by combining
Lemma \ref{lem_prop_logconvextail}\ref{item_loeffenrenaud} and (the proof of) Theorem 2 and Lemma 5 in \cite{Loeffen1}. Note that \eqref{verif_pos} and \eqref{verif_below0} trivially hold. Because $\lim_{x\downarrow 0}v'(x)=\frac2{\sigma^2 W^{(q)\prime}(\astar)}\leq \kappa_+$ as we are in case (ii), we also have $v_{\xi}'(x)\leq \kappa_+$ for $x>0$ since $v_{\xi}'$ is decreasing on $(0,\astar)$ by Lemma \ref{lem_prop_logconvextail}\ref{item_loeffenrenaud}. Hence $v_\xi$ satisfies all conditions of the verification lemma in case (ii).

Assume now that we are in case (i) so that $b_*\in\mathfrak B$ if $b_*>0$, recall \eqref{def_mathfrakB} and Lemma \ref{lem_bstar}\ref{item_b*sigma}. From the expression for $v_{\xi}$ we see that $v_{\xi}$ is continuous on $\mathbb R$ and by \eqref{repr_phi_derivs},  $v_{\xi}$ is twice continuously differentiable on $(0,c_*)\cup(c_*,b_*)\cup(b_*,\infty)$. If $b_*>0$ then $v_{\xi}$ is also twice continuously differentiable at $b_*$ because $\lim_{x\uparrow b_*}v_{\xi}'(x)=\kappa_+ - \int_{c_*}^{b_*} W^{(q)}(b_*-\mathrm d z)G_{r_*}(z)=1$ by differentiating \eqref{notation_simplif}  and Lemma \ref{lem_rstar}\ref{item_rstarpos}, whereas $\lim_{x\uparrow b_*}v_{\xi}''(x)=0$ by \eqref{repr_rstarprime} as $r_*'(b_*)=0$.
If $c_*>0$, then $\lim_{x\downarrow c_*} v_{\xi}'(x)=\kappa_+$ and in the UBV case $\lim_{x\downarrow c_*}v_{\xi}''(x)=0$ by \eqref{repr_phi_derivs} since $G_{r_*}(c_*)=0$ if $c_*>0$ and so $v_{\xi}$ is continuously differentiable at $c_*$ and in the UBV case twice continuously differentiable at $c_*$ if $c_*>0$. Moreover, it follows that $v_{\xi}''$ is bounded on $[\epsilon,\infty)$ for any $\epsilon>0$ in the UBV case. It remains to show that $v_\xi$ satisfies \eqref{verif_HJB}-\eqref{verif_below0}. Since $v_{\xi}(x)=f_{r_*}(x)$ for $x\leq 0$ and $r_*>0$, \eqref{verif_pos} and \eqref{verif_below0} hold (recall \eqref{notation_simplif}). For $x\in(0,c_*)$, $v_{\xi}'(x)=\kappa_+$ and for $x\in(b_*,\infty)$, $v_{\xi}'(x)=1$, whereas, if $b_*>0$, $v_{\xi}'(x)=\phi_{c_*,r_*}'(x)$ is (strongly) decreasing on $(c_*,b_*)$ by Lemma \ref{lem_phiprimequasiconvex} in combination with $v_{\xi}''(b_*)=0$. Hence \eqref{verif_deriv} holds as well. It remains to show \eqref{verif_HJB}. Recalling \eqref{def_h_Gr} and \eqref{notation_simplif}, we have, for $x\in(0,c_*)$, 
\begin{equation*}
\mathcal A_q v_{\xi}(x)=\mathcal A_q f_{r_*}(x)= G_{r_*}(x)\leq G_{r_*}(c_*)= 0
\end{equation*}
where the inequality is due to Lemma \ref{lem_cstar}\ref{item_Gr_quasiconc} and $G_{r_*}'(c_*)=G_{r_*(b_*)}'(c_*(b_*))>0$, which was shown in the proof of Lemma \ref{lem_cstar}\ref{item_contdiff_cstar}. 
Next we show that $\mathcal A_q \phi_{c_*,r_*}(x)=0$ for $x>c_*$. To this end, fix $b\geq b_*$. By the strong Markov property of $X$ for any $c\in[c_*,b_*]$ and $x\in[c,b]$, 
\begin{equation*}
\begin{split}
 \phi_{c_*,r_*}(x) = v_{b,c_*,r_*}(x) = & \mathbb{E}_x\left[\mathrm e^{-q(\tau_{b}^+\wedge \tau_{c}^-)} v_{b,c_*,r_*}(X_{\tau_{b}^+\wedge \tau_{c}^-})\right] \\
= & \phi_{c_*,r_*}(b) \mathbb{E}_x\left[\mathrm e^{-q\tau_{b}^+} \mathbf 1_{\{\tau_{b}^+< \tau_{c}^-\}} \right] + \mathbb{E}_x\left[\mathrm e^{-q \tau_{c}^-} \phi_{c_*,r_*}(X_{\tau_{c}^-})\mathbf 1_{\{\tau_{c}^- < \tau_{b}^+ \}}  \right],
\end{split}
\end{equation*}  
where we used that $D_t^{b,c_*,r_*}=C_t^{b,c_*,r_*}=0$ and so $U^{b,c_*,r_*}_t=X_t$ for $t\in[0,\tau_{b}^+\wedge \tau_{c}^-]$ under $\mathbb P_x$ when  $x\in[c,b]$. Hence by \eqref{twoex} and \eqref{overshoot_X}, for any $c\in(c_*,b_*)$, $x\mapsto \frac{\int_c^x\mathcal A_q \phi_{c_*,r_*}(z) W^{(q)}(x-z)\mathrm d z}{W^{(q)}(x-c)}$ is constant on $(c,b)$ and thus is constant on $(c,\infty)$ as $b\geq b_*$ was chosen arbitrarily. By taking limits as $x\downarrow c$ and using l'H\^opital's rule in the UBV case, it follows that this constant must be $0$ for any $c\in(c_*,b_*)$. So $\int_c^x\mathcal A_q \phi_{c_*,r_*}(z) W^{(q)}(x-z)\mathrm d z=0$ for all $c\in(c_*,b_*)$ and $x>c$, which implies $\mathcal A_q \phi_{c_*,r_*}(x)=0$ for almost every $x>c_*$ and thus for all $x>c_*$ because $\mathcal A_q \phi_{c_*,r_*}(x)$ is continuous on $(0,\infty)$ as $\phi_{c_*,r_*}\in\mathcal D_{\mathcal A}$. Hence $\mathcal A_qv_{\xi}(x) = 0$ for $x\in(c_*,b_*)$.
On the other hand, for $x>b_*$,
\begin{equation*}
	\begin{split}
\mathcal A_q v_{\xi}(x) = & \mathcal A_q v_{\xi}(x) - 	\frac1{\phi'_{c_*,r_*}(x)}\mathcal A_q \phi_{c_*,r_*}(x) \\
= & -\frac12\sigma^2 \frac{\phi''_{c_*,r_*}(x)}{\phi'_{c_*,r_*}(x)} - \int_0^x \int_{x-z}^x \left( v_{\xi}'(y)-\frac{\phi_{c_*,r_*}'(y)}{\phi'_{c_*,r_*}(x)}  \right) \mathrm d y \Pi(\mathrm d z) \\
& - \left( v_{\xi}(x)-\frac{\phi_{c_*,r_*}(x)}{\phi'_{c_*,r_*}(x)}  \right) [\overline\Pi(x)+q],
	\end{split}	
\end{equation*}
where
\begin{equation*}
\begin{split}
v_{\xi}'(y)-\frac{\phi_{c_*,r_*}'(y)}{\phi'_{c_*,r_*}(x)} = &
\begin{cases}
\phi_{c_*,r_*}'(y) \left( 1- \frac1{\phi_{c_*,r_*}'(x)} \right) & \text{if $y\in(0,b_*)$}, \\
1 - \frac{\phi_{c_*,r_*}'(y)}{\phi'_{c_*,r_*}(x)} & \text{if $y\in(b_*,x)$},
\end{cases} \\
v_{\xi}(x)-\frac{\phi_{c_*,r_*}(x)}{\phi'_{c_*,r_*}(x)} = & \int_{b_*}^x \left( v_{\xi}'(y)-\frac{\phi_{c_*,r_*}'(y)}{\phi'_{c_*,r_*}(x)}  \right) \mathrm d y + v_{\xi}(b_*)-\frac{\phi_{c_*,r_*}(b_*)}{\phi'_{c_*,r_*}(x)} \\
= & \int_{b_*}^x \left( 1 - \frac{\phi_{c_*,r_*}'(y)}{\phi'_{c_*,r_*}(x)}  \right) \mathrm d y + v_{\xi}(b_*) \left( 1- \frac1{\phi_{c_*,r_*}'(x)} \right).
\end{split}
\end{equation*}
Since $\phi_{c_*,r_*}'(x)$ is (strongly) increasing on $(b_*,\infty)$ by Lemma \ref{lem_phiprimequasiconvex} in combination with $v_{\xi}''(b_*)=0$ if $b_*>0$ or by Lemma \ref{lem_bstar}\ref{item_phi00} if $b_*=0$ and since $\phi_{c_*,r_*}'(y)= v_{\xi}'(y)\geq 1$ for $y\in(0,b_*)$ and $v_{\xi}(b_*)\geq 0$ by \eqref{verif_pos}-\eqref{verif_deriv}, it follows that $\mathcal A_q v_{\xi}(x)\leq 0$ for $x>b_*$. Since $\mathcal A_q v_{\xi}(x)$ is continuous on $(0,\infty)$, we conclude that $v_\xi$ satisfies \eqref{verif_HJB}.
\end{proof}


\section{Numerical example}\label{sec:example}

In this section we assume the spectrally negative L\'evy process $X$ is given by
\begin{equation*}
X_t = X_0 + p t + \sigma B_t - \sum_{i=1}^{N_t} Y_i, \quad t\geq 0,
\end{equation*}
where $p>0$, $\sigma\geq 0$,  $B=\{B_t:t\geq 0\}$ is a standard Brownian motion, $N=\{N_t:t\geq 0\}$ is a Poisson process with intensity $\eta\geq0$, $Y_1,Y_2,\ldots$ is a sequence of i.i.d.~random variables that are exponentially distributed with parameter $\beta>0$ and $B$,  $N$ and $(Y_i)_{i\geq 1}$ are assumed to be independent. The tail of the  L\'evy measure in this case is $\overline\Pi(\theta)=\eta \mathrm e^{-\beta \theta}$, which is log-convex and so Theorem \ref{thm_main_detailed} applies. In this case an explicit expression for the scale function $W^{(q)}$ can be found
as a sum consisting of two or three (depending on whether $\sigma=0$ or $\sigma>0$ respectively) exponential terms, see e.g.~\cite{scalereview}*{Example 1.3}.\footnote{In general explicit expressions for the scale function do not always exist in which case one can resort to numerical Laplace inversion via \eqref{def_scale} in order to compute $W^{(q)}$, see e.g. \cite{scalereview}*{Section 5}.} The parameter(s) of the optimal strategy  can be numerically obtained as follows.

\begin{itemize}[itemsep=0em]
	\item Compute $\astar$ which, if non-zero, is the unique (as $\overline\Pi$ is completely monotone, see \cite{loeffen2}*{Corollary 1}) root of $W^{(q)\prime\prime}$ on $(0,\infty$). In this specific example $\astar$ admits an explicit expression if $\sigma=0$ and if $\sigma>0$ one can easily obtain an explicit upper bound $a_{\max}$ for $\astar$  by letting $a_{\max}$ be the unique root of a strictly increasing function $f$ consisting of the sum of two exponential terms and satisfying $\lim_{x\to\infty}f(x)=\infty$ and $f(x)\leq W^{(q)\prime\prime}(x)$ for all $x>0$.
	
	\item If $\sigma>0$, check if $\frac12\sigma^2\kappa_+ W^{(q)\prime}(\astar)\geq 1$. If so the pure dividend barrier strategy at $\astar$ is optimal. If not, the $(b_*,c_*,r_*)$-strategy is optimal and continue as follows to compute $b_*,c_*,r_*$.
	
	\item Compute $x_h$ which is the unique root of the function $h$ in \eqref{def_h_Gr}. Because for this example $\int_0^1\theta\Pi(\mathrm d\theta)<\infty$, \eqref{h_specialcase} applies,  and so, as $p\in(0,\infty)$, we have $x_h\in [0,p/q]$. If $\astar=0$, then $b_*=c_*=0$ and $r_*$ is the unique root in $(0,x_h)$ of $r\mapsto h(r)-p(1-1/\kappa_-)$, see Lemma \ref{lem_bstar}\ref{item_b*is0}. If $\astar>0$, proceed as follows.
	
	\item Determine $b_{\min}:=\inf\mathfrak B$ which is the unique root of $b\to\frac12\sigma^2\kappa_+ W^{(q)\prime}(b)- 1$ in $(0,\astar)$. If $\sigma=0$, set $b_{\min}=0$.
	
	\item Determine the function $\bar c(b)$ for $b\in(b_{\min},\astar)$, by first checking  if  $\bar c(b)=b$  (which corresponds to $\zeta(b)\leq 0$) and if not  compute  $\bar c(b)$ by finding the unique root in $(0,x_h\wedge b)$ of the function $\zeta$ that appeared in the proof of Lemma \ref{lem_rstar}. Set $\bar c(b_{\min})=0$.
	
	\item Determine the function $r_*(b,c)$ for $b\in[b_{\min},\astar)$ (excluding $b=b_{\min}$ if $\sigma>0$) and $c\in[0,\bar c(b)]$ by locating the unique root in $(0,x_h)$ of $r\mapsto \int_c^b W^{(q)}(b-\mathrm d z)G_r(z)-(\kappa_+-1)$, see Lemma \ref{lem_rstar}.  Set $r(b_{\min},0)=0$ if $\sigma>0$.
	
	\item  Determine the function $c_*(b)$ for $b\in[b_{\min},\astar)$ by finding the maximiser of $r_*(b,c)$  over $c\in[0,\bar c(b)]$ which is easy to numerically do because Proposition \ref{prop_quasiconc_for_c} states there is a unique local maximum.
	
	\item Compute $b_*$ by finding the maximiser of $r_*(b)=r_*(b,c_*(b))$ over $b\in[b_{\min},\astar)$ which is again easy to do numerically by Lemma \ref{lem_rcstar_quasiconc}. Then compute $c_*=c_*(b_*)$ and $r_*=r_*(b_*)$.
\end{itemize}

\begin{table}
\resizebox{\columnwidth}{!}{
	\begin{tabular}{l l l l l l l  | l l l l l  l }
		\multicolumn{7}{c}{Input} & \multicolumn{6}{c}{Output} \\
		$p$ & $\eta$ & $\beta$ & $\sigma$ & $q$ & $\kappa_+$ & $\kappa_-$ & $b_*$ & $c_*$ & $r_*$  & $b_{\mathrm{min}}$ & $\astar$ &  $x_h$\\
		\hline
		20.0 & 8.0 & 0.8 & 5.0 & 0.1 & 1.5 & 7.0 &    12.8850 &  2.7217  &  11.9408   &  0.2691  &  20.4472 &  100.0 \\
		12.0 & 5.0 & 0.8 & 3.0 & 0.2 & 1.4 & 1.9 & 	5.9000  &     0  & 11.1840    & 0.1302  &  11.2119  &  28.75 \\
		5.0 & 15.0 & 1.0 & 2.0 & 0.2 & 2.0 & 3.0 & & & & & 0.3426 & 
		\\
		11.9 & 10.0 & 0.85 &  0 & 0.05 & 1.4 & 2.0 &  0 & 0 &  0.8208 & 0 & 0.3451 & 5.3021 \\
		0.19 & 0.5 & $\frac1{0.09}$ & 0.1 & 0.4 & $\frac1{0.81}$ & $\frac1{0.81}$  &  0.0541 & 0 & 0.2376 & 0.0056 & 0.1433 & 0.3645 \\
		
	\end{tabular}	
}
	\caption{Contains the input and corresponding out parameters of five different cases. The third row corresponds to a case where the pure dividend barrier strategy at $\astar$ is optimal. In the other four cases the $(b_*,c_*,r_*)$-strategy is optimal.}
	\label{table}
\end{table}

We implemented this procedure and Table \ref{table} gives the parameter(s) of the optimal strategy in a few cases. The input parameters were chosen in order to showcase the different type of strategies that can be optimal (pure dividend versus $(b_*,c_*,r_*)$, $b_*>0$ versus $b_*=0$, $c_*>0$ versus $c_*=0$). The last row in Table \ref{table} corresponds to the base case parameters selected in Section 5 of \cite{GajekKuciniski}, which recall deals with the special case $\kappa_+ = \kappa_-$. We tried to reproduce the plots in Figure 2 in \cite{GajekKuciniski} in order to test our implementation, but although we got similar shapes of $b_*$ and $-r_*$  as functions of each of the four input parameters in that figure, we obtained much lower values than in \cite{GajekKuciniski}, which is illustrated by the last row of Table \ref{table}. Note that in their plots the constraint $r_*<x_h$ (recall Lemma \ref{lem_cstar}\ref{item_bound_rc}) is not satisfied.

\begin{figure}
\centering
\includegraphics[scale=0.25,trim={3cm 0 0 0},clip]{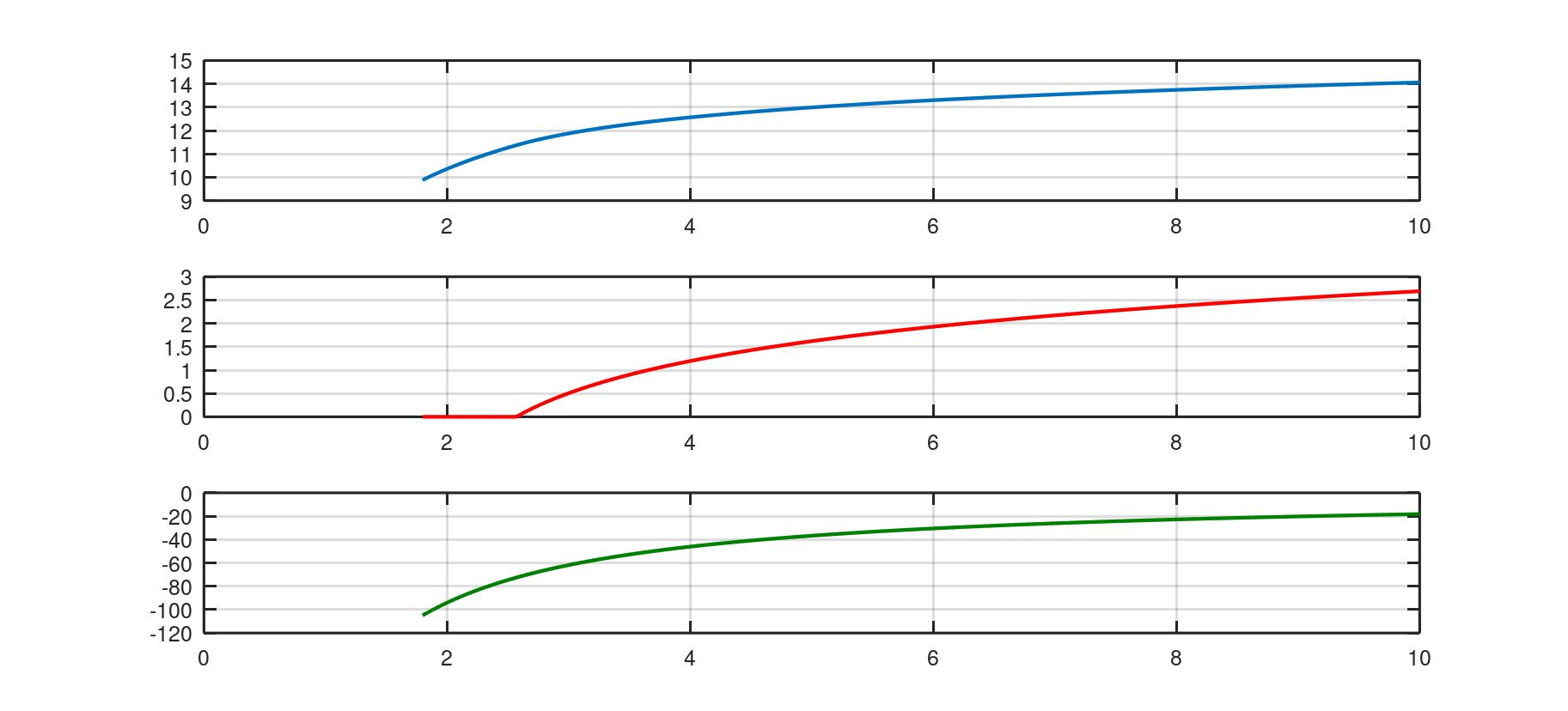}
\caption{Contains plots of the optimal parameters $b_*$ (top plot), $c_*$ (middle plot) and $-r_*$ (bottom plot) as a function of $\kappa_-\in[\kappa_+,10]$ in the case where the input parameters are $p=21.4$, $\eta=10.0$, $\beta=0.88$, $\sigma=3.0$, $q=0.05$ and $\kappa_+=1.8$. In this case $\astar=21.46$ which is an upper bound for $b_*$ and $x_h= 200.73$ which is an upper bound for $c_*+r_*$.}
\label{figure}
\end{figure}

In Figure \ref{figure} we provided plots of $b_*$, $c_*$ and $-r_*$ as a function of $\kappa_-$ for a case where the $(b_*,c_*,r_*)$ is optimal, see the caption of Figure \ref{figure} for the values of the input parameters. We see from the figure that all three parameters $b_*$, $c_*$ and $-r_*$ are increasing in $\kappa_-$. This makes sense: as $\kappa_-$ increases it is more costly to inject capital when the surplus is strictly negative, leading to a smaller $r_*$ being optimal while increasing $c_*$ and $b_*$ means that there are less time points (within a given finite deterministic time interval $[0,t]$) where capital needs to be injected from a strictly negative surplus level.

\section{Appendix}\label{sec:appendix}

\paragraph{Proof of \eqref{valuefunc_at_c} in the UBV case}

Fix $b>c>0$, $r>0$ and assume the UBV case. We leave the $c=0$ case until the end. We are going to prove \eqref{valuefunc_at_c} by an approximation argument. Fix $\epsilon\in(0,c)$  and let $(D(\epsilon),C(\epsilon))=\{(D_t(\epsilon),C_t(\epsilon)):t\geq 0\}$ be the pair of processes with left-continuous and increasing sample paths starting at $0$ that correspond to the strategy where dividends are paid out according to a barrier strategy at level $b$ and where injections are made to bring the capital back up to the level $c$ whenever it is strictly below the level $c-\epsilon$. We refrain from rigorously constructing $(D,C)$ but this is not hard to do. Let $U_t(\epsilon)=X_t-D_t(\epsilon)+C_t(\epsilon)$, $T(\epsilon)=\inf\{t>0:U_t(\epsilon)<-r\}$ and denote, for $x\in\mathbb R$, 
\begin{equation*}
\begin{split}
	v_\epsilon^{D}(x) := \mathbb E_x \left[ \int_0^{T(\epsilon)} \mathrm e^{-qt} \mathrm d  D_t(\epsilon)\right], \quad &
	v_\epsilon^{C}(x) := \mathbb E_x \left[ \int_0^{T(\epsilon)} \mathrm e^{-qt} \mathrm d  C_t(\epsilon)\right], \\
	v_\epsilon^{C^+}(x) := \mathbb E_x \left[ \int_0^{T(\epsilon)} \mathrm e^{-qt} \mathrm d  C^+_t(\epsilon)\right], \quad & 
	\end{split}
\end{equation*}
where  
$C_t^{+}(\epsilon)=C_t(\epsilon)+\sum_{0\leq s< t} (U_s(\epsilon)\wedge 0)$ consist of the capital injections up to time $t$ that do no include those that bring the capital level back up to $0$. By construction of $(D(\epsilon),C(\epsilon))$ and the $(b,c,r)$-strategy we have,  for any $t\in[0,T^{b,c,r}]$, $T(\epsilon)$, $D_t(\epsilon)$, $C_t(\epsilon)$ and $C_t^+(\epsilon)$ increase monotonically and converge to respectively $T^{b,c,r}$, $D^{b,c,r}_t$, $C^{b,c,r}_t$ and $C^{b,c,r,+}_t$ as $\epsilon\downarrow 0$. 
Hence by integration by parts and the monotone convergence theorem, for any $x\in\mathbb R$,
\begin{equation*}
\begin{split}
\lim_{\epsilon\downarrow 0}	v_\epsilon^{D}(x) = \mathbb E_x \left[ \int_0^{T^{b,c,r}} \mathrm e^{-qt} \mathrm d  D^{b,c,r}_t \right], & \quad  \lim_{\epsilon\downarrow 0}	v_\epsilon^{C}(x) = \mathbb E_x \left[ \int_0^{T^{b,c,r}} \mathrm e^{-qt} \mathrm d  C^{b,c,r}_t \right], \\
\lim_{\epsilon\downarrow 0}	v_\epsilon^{C^+}(x) = \mathbb E_x \left[ \int_0^{T^{b,c,r}} \mathrm e^{-qt} \mathrm d  C^{b,c,r,+}_t \right] . &
\end{split}
\end{equation*} 
Consequently,
\begin{equation}\label{limit_valueatc}
v_{b,c,r}(c) = \lim_{\epsilon\downarrow 0}	v_\epsilon^{D}(c) -\kappa_- \lim_{\epsilon\downarrow 0}	v_\epsilon^{C}(c) - (\kappa_+-\kappa_-)\lim_{\epsilon\downarrow 0}	v_\epsilon^{C^+}(c).
\end{equation}
We will next calculate  $v_\epsilon^{D}(c)$, $v_\epsilon^{C}(c)$ and $v_\epsilon^{C^+}(c)$.
Clearly, for $x<c-\epsilon$, $v_\epsilon^{D}(x) = v_\epsilon^{D}(c)\mathbf 1_{\{x\geq -r\}}$.
Hence,  using the strong Markov property, \eqref{value_barrierstrat}, \eqref{overshoot_refl} with $f(x)=\mathbf 1_{\{x\geq -r\}}$ (which is applicable as $c-\epsilon\geq -r$) and \eqref{hprime},
\begin{equation*}
	\begin{split}
		v_\epsilon^{D}(c)
		= & \mathbb E_c \left[  \int_0^{S_{b,c-\epsilon}} \mathrm e^{-qt} \mathrm d (X_t-X_t^b) \right]  + \mathbb E_c  \left[ \mathrm e^{-q S_{b,c-\epsilon}}  v_\epsilon^{D}(X^b_{S_{b,c-\epsilon}})  \right] \\
		= & \frac{W^{(q)}(\epsilon)}{W^{(q)\prime}(b-(c-\epsilon))} +
		v_\epsilon^{D}(c)  \\
		& +  v_\epsilon^{D}(c) \int_{c-\epsilon}^b  h'(z+r) \left[ \frac{W^{(q)}(\epsilon)}{W^{(q)\prime}(b-(c-\epsilon))}  W^{(q)}(b-\mathrm dz) - W^{(q)}(c-z)\mathrm dz \right].
	\end{split}
\end{equation*}	
Solving for $v_\epsilon^{D}(c)$ yields,
\begin{equation*}
	v_\epsilon^{D}(c) = \frac{-1}{ \int_{c-\epsilon}^b  h'(z+r) \left[W^{(q)}(b-\mathrm dz)- \frac{ W^{(q)\prime}(b-(c-\epsilon)) }{ W^{(q)}(\epsilon) }   W^{(q)}(c-z) \mathrm dz   \right]   }.
\end{equation*}	
For  $x< c-\epsilon$, $v_\epsilon^{C}(x)=  (v_\epsilon^{C}(c)+c-x) \mathbf 1_{\{x\geq -r\}}$ and so via \eqref{overshoot_refl} with $f(x)= ( v_\epsilon^{C}(c) + c+r) \mathbf 1_{\{x\geq -r\}} - (x+r)\mathbf 1_{\{x\geq -r\}}$, \eqref{def_h_Gr} and \eqref{hprime},
\begin{equation*}
	\begin{split}
		v_\epsilon^{C}(c)
		= & \mathbb E_c  \left[ \mathrm e^{-q S_{b,c-\epsilon}}  v_\epsilon^{C^-}(X^b_{S_{b,c-\epsilon}})  \right] \\
		= & v_\epsilon^{C}(c)  + \frac{W^{(q)}(\epsilon)}{W^{(q)\prime}(b-(c-\epsilon))} +  \int_{c-\epsilon}^b  \left(   (v_\epsilon^{C^-}(c) + c+ r) h'(z+r) - h(z+r) \right) \\
		& \times \left[ \frac{W^{(q)}(\epsilon)}{W^{(q)\prime}(b-(c-\epsilon))}  W^{(q)}(b-\mathrm dz) - W^{(q)}(c-z)\mathrm dz \right].
	\end{split}
\end{equation*}	
Solving for $v_\epsilon^{C}(c)$ yields,
\begin{equation*}
	v_\epsilon^{C}(c) = - c -r +  \frac{-1 + \int_{c-\epsilon}^b    h(z+r)   \left[ W^{(q)}(b-\mathrm dz)- \frac{ W^{(q)\prime}(b-(c-\epsilon)) }{ W^{(q)}(\epsilon) }   W^{(q)}(c-z) \mathrm dz   \right] }{ \int_{c-\epsilon}^b  h'(z+r) \left[W^{(q)}(b-\mathrm dz)- \frac{ W^{(q)\prime}(b-(c-\epsilon)) }{ W^{(q)}(\epsilon) }   W^{(q)}(c-z) \mathrm dz   \right]   }.
\end{equation*}	
Similarly, for  $x< c-\epsilon$, $v_\epsilon^{C^+}(x)=  (v_\epsilon^{C^+}(c)+c) \mathbf 1_{\{x\geq -r\}} - x\mathbf 1_{\{x\geq 0\}}$ and so via \eqref{overshoot_refl} with $f(x)= (v_\epsilon^{C^+}(c)+c) \mathbf 1_{\{x\geq -r\}} - x\mathbf 1_{\{x\geq 0\}}$ (which is applicable as $c-\epsilon\geq 0$), \eqref{def_h_Gr} and \eqref{hprime},
\begin{equation*}
	\begin{split}
		v_\epsilon^{C^+}(c)
		= & \mathbb E_c  \left[ \mathrm e^{-q S_{b,c-\epsilon}}  v_\epsilon^{C^+}(X^b_{S_{b,c-\epsilon}})  \right] \\
		= & v_\epsilon^{C^+}(c)  +  \frac{W^{(q)}(\epsilon)}{W^{(q)\prime}(b-(c-\epsilon))} + \int_{c-\epsilon}^b  \left( (v_\epsilon^{C^+}(c) +c) h'(z+r)  - h(z) \right) \\
		& \times \left[ \frac{W^{(q)}(\epsilon)}{W^{(q)\prime}(b-(c-\epsilon))}  W^{(q)}(b-\mathrm dz) - W^{(q)}(c-z)\mathrm dz \right].
	\end{split}
\end{equation*}	
Solving for $v_\epsilon^{C^+}(c)$ yields,
\begin{equation*}
	v_\epsilon^{C^+}(c) = - c +  \frac{ -1 + \int_{c-\epsilon}^b h(z) \left[ W^{(q)}(b-\mathrm dz)- \frac{ W^{(q)\prime}(b-(c-\epsilon)) }{ W^{(q)}(\epsilon) }   W^{(q)}(c-z) \mathrm dz   \right] }{ \int_{c-\epsilon}^b  h'(z+r) \left[W^{(q)}(b-\mathrm dz)- \frac{ W^{(q)\prime}(b-(c-\epsilon)) }{ W^{(q)}(\epsilon) }   W^{(q)}(c-z) \mathrm dz   \right]   }.
\end{equation*}	
Because $W^{(q)}(z)=0$ for $z<0$, $h'$ and $h$ are bounded on sets of the form $[\delta,b+r]$ for any $\delta\in(0,b+r)$ and
by \eqref{derivscale_at0} and l'H\^opital's rule,
\begin{equation*}
\lim_{\epsilon\downarrow 0} \frac{\int_{c-\epsilon}^cW^{(q)}(c-z)\mathrm dz}{W^{(q)}(\epsilon)}=\lim_{\epsilon\downarrow 0} \frac{\int_{0}^\epsilon W^{(q)}(z)\mathrm dz}{W^{(q)}(\epsilon)}
=\lim_{\epsilon\downarrow 0} \frac{W^{(q)}(\epsilon)}{W^{(q)\prime}(\epsilon)}=0,
\end{equation*}
we see that \eqref{valuefunc_at_c} holds via \eqref{limit_valueatc}. The case $c=0$ then follows by taking limits as $c\downarrow 0$ using that for any $t\in[0,T^{b,0,r}]$, $T^{b,c,r}$, $D^{b,c,r}_t$, $C^{b,c,r}_t$ and $C_t^{b,c,r,+}$ decrease monotonically and converge to respectively $T^{b,0,r}$, $D^{b,0,r}_t$, $C^{b,0,r}_t$ and $C^{b,0,r,+}_t$ as $c\downarrow 0$. 
\exit

\section*{Acknowledgements}
This work is partially supported by the National Science Centre under the grant
 2021/41/B/HS4/00599. Part of the work was completed while the second author was visiting
 the University of Manchester. We are
 grateful to the LMS for supporting this visit by an LMS visitors
 grant (reference: 21610). We would also like to thank Mingyu Zhang for her help with the numerical implementation in Section \ref{sec:example}.

\end{document}